\documentclass[12pt]{amsart}

\usepackage{accents}
\usepackage{appendix}
\usepackage{amsfonts}
\usepackage{amsmath}
\usepackage{amssymb}	
\usepackage{amsthm,bm}
\usepackage{array,booktabs,multirow}
\usepackage{braket}
\usepackage{centernot}
\usepackage{cite}
\usepackage{comment}
\usepackage{dsfont}
\usepackage{mathrsfs}  
\usepackage{mathalfa}
\usepackage[shortlabels]{enumitem}
\usepackage{etoolbox}
\usepackage{float}
\usepackage[hang, flushmargin]{footmisc}
\usepackage{latexsym}
\usepackage{lipsum}
\usepackage{needspace}
\usepackage{tikz}
\usepackage{tikz-cd}
\usepackage{hyperref}
\usetikzlibrary{matrix,arrows,decorations.pathreplacing}
\usetikzlibrary{arrows.meta}
\usepackage{diagbox}
\usepackage{adjustbox}

\makeatletter
\def\namedlabel#1#2{\begingroup
   \def\@currentlabel{#2}%
   \label{#1}\endgroup
}
\makeatother

\theoremstyle{plain}
\newtheorem{thm}{Theorem}[section]
\newtheorem{cor}[thm]{Corollary}
\newtheorem{lem}[thm]{Lemma}
\newtheorem{prop}[thm]{Proposition}

\theoremstyle{definition}

\newtheorem{defn}[thm]{Definition}

\theoremstyle{remark}

\setlist[enumerate,1]{leftmargin=2em}

\def\A{\mathcal A}

\def\G{\widetilde{G}}
\def\U{\mathcal U}

\def\I{\mathbb I}
\def\S{\mathfrak S}
\def\Mat{{\rm Mat}}
\def\GL{{\rm GL}}

\def\sl{\mathfrak{sl}}
\def\F{\mathbb F}

\def\g{\mathfrak g}
\def\gl{\mathfrak{gl}}

\title[$\boxtimes$-modules determined by four complementary subspaces]
{Modules over the tetrahedron algebra determined by four mutually complementary subspaces}

\author{Hau-Wen Huang}
\address[H.-W. Huang]{
Department of Mathematics\\
National Central University\\
Taoyuan City, Taiwan}
\email{hauwenh@math.ncu.edu.tw}

\author{Chia-An Liu}
\address[C.-A. Liu]{
Department of Mathematics\\
Soochow University\\
Taipei City, Taiwan}
\email{liuca@scu.edu.tw}

\begin{document}

\begin{abstract} 
The tetrahedron algebra $\boxtimes$ is a Lie algebra defined by generators $x_{ij}$ for all distinct $i,j\in \{0,1,2,3\}$ subject to a set of relations, which gives a presentation of the three-point $\mathfrak{sl}_2$ loop algebra. Let $n$ be any positive integer.
We show that a $2n$-dimensional vector space $U$ containing four $n$-dimensional mutually complementary subspaces $U_0, U_1, U_2, U_3$ admits a unique $\boxtimes$-module structure such that each $x_{ij}$ acts on $U_i$ and $U_j$ as $-1$ and $1$, respectively. 
These modules are parameterized by $n \times n$ matrices $A$ such that $A$ and $A-I$ are invertible. 
Furthermore, we establish a dictionary between the representation theory of these $\boxtimes$-modules and classical matrix theory.
\end{abstract}

\maketitle



\allowdisplaybreaks

\section{Introduction}\label{sec:intro}

Throughout this paper, the notation $n$ always denotes a positive integer and the underlying field $\F$ is of characteristic different from $2$. 
All matrices, vector spaces, Lie algebras, modules, tensor products, and polynomials are over $\F$, and the irreducibility of polynomials is always understood to be over $\mathbb{F}$. All bases of vector spaces are assumed to be ordered.

For any positive integers $m$ and $k$, 
let $\Mat_{m\times k}$ be the vector space consisting of $m\times k$ matrices whose rows are indexed by $0, 1, \ldots, m-1$ and columns are indexed by $0,1,\ldots, k-1$. We write $\Mat_m=\Mat_{m\times m}$ and $\F^m=\Mat_{m\times 1}$. For any positive integer $m$, let $\GL_m$ denote the general linear group of degree $m$.

Recall that the general linear Lie algebra $\gl_n$ consists of all elements in $\Mat_n$ equipped with the standard Lie bracket 
$$
[a,b]=ab-ba
\qquad 
\hbox{for all $a,b\in \gl_n$}.
$$
The special linear Lie algebra $\sl_n$ is the Lie subalgebra of $\gl_{n}$ consisting of all $a\in \gl_n$ with trace zero. 
The Lie algebra $\sl_2$ has the basis $e,f,h$ where 
$$
e=\begin{pmatrix}
0 &1
\\
0 &0
\end{pmatrix},
\qquad 
f=\begin{pmatrix}
0 &0
\\
1 &0
\end{pmatrix},
\qquad 
h
=\begin{pmatrix}
1 &0
\\
0 &-1
\end{pmatrix}.
$$ 
These matrices satisfy the relations
$$
[h,e] = 2e, \qquad [h,f] = -2f, \qquad [e,f] = h.
$$
The basis $e,f,h$ is called the \textit{Chevalley basis} for $\sl_2$. 
Let 
$x = 2e - h$, $y = -2f - h$ and $z = h$. 
Then 
\begin{gather}
\label{equitablebasis}
x=\begin{pmatrix}
-1 & 2
\\
0 & 1
\end{pmatrix},
\qquad
y=\begin{pmatrix}
-1 & 0
\\
-2 & 1
\end{pmatrix},
\qquad
z=\begin{pmatrix}
1 & 0
\\
0 & -1
\end{pmatrix}.
\end{gather}
Moreover $x,y,z$ give a basis for $\sl_2$ satisfying the relations
\begin{gather}
\label{sl2:equitrel}
[x,y] = 2x + 2y, \qquad [y,z] = 2y + 2z, \qquad [z,x] = 2z + 2x.
\end{gather}
The basis $x,y,z$ is called the {\it equitable basis} for $\sl_2$ \cite{equsl2:2011}. 
The Lie algebra $\sl_2$ plays a foundational role across algebraic combinatorics, representation theory, and mathematical physics, showcasing deep connections with Leonard pairs  \cite{K&sl2,lp&equ2010,lp&equ2011,Askeyscheme,Brown2013,DH&Racah:2026}, Askey--Wilson algebras \cite{uaw&equit2011,SH:2020,Huang:RW,AW&so3:2027,Huang:CG}, Boolean lattices \cite{sl2&poset1980,sl2&poset1982}, association schemes \cite{Huang:CG&Hamming,Huang:CG&Johnson,
odd:2026,Huang:CG&Grassmann,Watanabe2020,halved:2024,hypercube2002,halved:2023,dualpolar:2022,Boyd:2013},  and integrable systems \cite{R&LD2014,BI2014-2,CG2013,R&BI2015}.

The tensor product of the matrices in \eqref{equitablebasis} with the $n \times n$ identity matrix $I$ gives a $2n$-dimensional $\mathfrak{sl}_2$-module $G_n$. More explicitly,  the matrix representations of $x,y,z$ with respect to a basis for $G_n$ are given by 
\begin{gather}
\label{xyzonG}
\begin{pmatrix}
-I & 2I
\\
O & I
\end{pmatrix},
\qquad
\begin{pmatrix}
-I & O
\\
-2 I & I
\end{pmatrix},
\qquad
\begin{pmatrix}
I & O
\\
O & -I
\end{pmatrix},
\end{gather}
respectively.
Although the $\sl_2$-module $G_n$ is merely a direct sum of $n$ copies of the two-dimensional irreducible $\sl_2$-module, it can be geometrically characterized in terms of three  mutually complementary subspaces:

\begin{thm}
\label{thm:3&sl2}
\begin{enumerate}
\item There exists a unique triple of $n$-dimensional subspaces $U_1,U_2,U_3$ of $G_n$ satisfying the following conditions: 
\begin{description}
\item[(SL0)] $U_i\cap U_j=\{0\}$ for all distinct $i,j\in \{1,2,3\}$.

\item[(SL1)]  $x$ acts on $U_1$ and $U_2$ as $-1$ and $1$, respectively.

\item[(SL2)] $y$ acts on $U_2$ and $U_3$ as $-1$ and $1$, respectively.

\item[(SL3)] $z$ acts on $U_3$ and $U_1$ as $-1$ and $1$, respectively.
\end{description}

\item 
Let $U$ denote a $2n$-dimensional vector space containing three $n$-dimensional subspaces $U_1,U_2,U_3$ that satisfy {\rm \textbf{(SL0)}}. 
Then $U$ admits a unique $\sl_2$-module structure satisfying {\rm \textbf{(SL1)}--\textbf{(SL3)}}. 
In particular, the $\sl_2$-module $U$ is isomorphic to $G_n$. 
\end{enumerate}
\end{thm}

Recall that given a Lie algebra $\mathfrak{g}$, a bilinear form $\langle \cdot, \cdot \rangle$ on a $\mathfrak{g}$-module $U$ is said to be {\it $\mathfrak{g}$-invariant} if
$$
\langle au, v \rangle + \langle u, av \rangle = 0 
\qquad
\text{for all $a \in \mathfrak{g}$ and all $u,v \in U$}.
$$   
Building upon Theorem \ref{thm:3&sl2}, we have the following geometric characterization of $\sl_2$-invariant bilinear forms on $G_n$:

\begin{thm}
\label{thm:Gn&bf}
Let $U_1,U_2,U_3$ denote the unique $n$-dimensional subspaces of $G_n$ satisfying {\rm \textbf{(SL0)}--\textbf{(SL3)}}. Then for any  bilinear form $\langle \cdot, \cdot \rangle$ on $G_n$, the bilinear form $\langle \cdot, \cdot \rangle$ is $\sl_2$-invariant if and only if 
$\langle U_i, U_i\rangle=\{0\}$ for all $i\in \{1,2,3\}$.
\end{thm}

Let $t$ be an indeterminate and let $\F[t,t^{-1},(t-1)^{-1}]$ denote the $\F$-algebra of Laurent polynomials in $t$ and $t-1$ with coefficients in $\F$. The vector space
$$
\sl_2 \otimes \F[t,t^{-1},(t-1)^{-1}]
$$
inherits a Lie algebra structure with the Lie bracket given by 
$$
[a \otimes f(t), b \otimes g(t)] = [a,b] \otimes f(t)g(t) 
$$
for all $a,b \in \sl_2$ and $f(t),g(t) \in \F[t,t^{-1},(t-1)^{-1}]$.
The Lie algebra $\sl_2 \otimes \F[t,t^{-1},(t-1)^{-1}]$ is called the {\it three-point $\sl_2$ loop algebra}.
The three-point $\sl_2$ loop algebra admits a presentation \cite{tet05,Elduque:2007} that naturally leads to the following definition of the tetrahedron algebra:

\begin{defn}
[\!\!{\cite[Definition 1.1]{tet05}}]
\label{defn:tetAlgebra}
Let $\boxtimes$ denote the Lie algebra defined by the generators
$$
\{x_{ij} \mid i,j \in \mathbb{I},\, i \neq j\}, \qquad 
\I:=\{0,1,2,3\}
$$
subject to the following relations:
\begin{enumerate}
    \item For distinct $i,j \in \I$,
    $$
    x_{ij} + x_{ji} = 0.
    $$
    \item For mutually distinct $i,j,k \in \I$,
    $$
    [x_{ij}, x_{jk}] = 2x_{ij} + 2x_{jk}.
    $$
    \item For mutually distinct $i,j,k,\ell \in \I$,
    $$
    [x_{ij}, [x_{ij}, [x_{ij}, x_{k\ell}]]] = 4[x_{ij}, x_{k\ell}].
    $$
\end{enumerate}
The Lie algebra $\boxtimes$ is called the \textit{tetrahedron algebra}. By Definition \ref{defn:tetAlgebra}(i), the tetrahedron algebra $\boxtimes$ is generated by $x_{12}$, $x_{23}$, $x_{31}$, $x_{03}$, $x_{01}$, $x_{02}$. 
\end{defn}

Since its introduction \cite{tet05}, the tetrahedron algebra $\boxtimes$ has been extensively studied from both structural and representation-theoretic perspectives. Structurally, $\boxtimes$ admits an $\mathfrak{S}_4$-symmetry \cite{tet05,Elduque:2007} and decomposes into a direct sum of three Onsager algebras \cite{tet05,Elduque:2007,Lee:Tet:2024,Lee:Onsager:2026}. On the representation-theoretic side, its finite-dimensional irreducible modules have been classified over an algebraically closed field of characteristic $0$ in terms of evaluation modules \cite{tet07} and linked to tridiagonal pairs of Krawtchouk type \cite{tet07,tet08,ItoTerwilliger:Krawtchouk:2007,Morales:Tet:2022,MoralesPagaygay:2025}, bidiagonal triads \cite{FunkNeubauer:2022}, and the standard modules of Hamming and Doob graphs \cite{MoralesPascasio:2014,Doob1997}. Moreover, a quantum analogue of $\boxtimes$, known as the $q$-tetrahedron algebra $\boxtimes_q$, has been introduced and studied in connection with $U_q(\mathfrak{sl}_2)$ loop algebras, $q$-inverting pairs, tridiagonal pairs of $q$-geometric type, and distance-regular graphs \cite{qtet07-1,qtet07-2,qtet09}.

Specifically, the isomorphism $\boxtimes \to \sl_2 \otimes \F[t,t^{-1},(t-1)^{-1}]$ shown in \cite[Corollary 1.18(i)]{Elduque:2007} and \cite[Proposition 6.5]{tet05} realizes this presentation:

\begin{align*}
x_{12} &\mapsto x \otimes 1, & x_{03} &\mapsto y \otimes t + z \otimes (t-1), \\
x_{23} &\mapsto y \otimes 1, & x_{01} &\mapsto z \otimes (1-t^{-1}) - x \otimes t^{-1}, \\
x_{31} &\mapsto z \otimes 1, & x_{02} &\mapsto x \otimes (1-t)^{-1} + y \otimes t(1-t)^{-1}.
\end{align*}
Let $\A_n$ denote the set consisting of all $A \in \Mat_n$ with $A,A-I\in \GL_n$. 
Given any $A\in \A_n$, there exists an algebra homomorphism $\F[t,t^{-1},(t-1)^{-1}] \to \Mat_n$ that maps $t \mapsto A$. Moreover, this induces a Lie algebra representation $\sl_2 \otimes \F[t,t^{-1},(t-1)^{-1}]\to \gl_{2n}$ defined by
\begin{eqnarray*}
u\otimes f(t) &\mapsto & u\otimes f(A)
\end{eqnarray*}
for all $u\in \sl_2$ and $f(t)\in \F[t,t^{-1},(t-1)^{-1}]$, 
where $u\otimes f(A)$ is viewed as a $2n\times 2n$ matrix under the natural identification of $\Mat_2 \otimes \Mat_n$ with $\Mat_{2n}$. 
Consequently, this gives rise to a $2n$-dimensional $\sl_2 \otimes \F[t,t^{-1},(t-1)^{-1}]$-module, as well as a $\boxtimes$-module, which we denote by $\G_A$.  
More explicitly, 
the matrix representations of $x_{12}$, $x_{23}$, $x_{31}$, $x_{03}$, $x_{01}$, $x_{02}$ with respect to a natural basis for $\G_A$ are given by 
\begin{equation}\label{xijonGA}
\begin{gathered}
\begin{pmatrix}
-I & 2I
\\
O & I
\end{pmatrix},
\quad
\begin{pmatrix}
-I & O
\\
-2I & I
\end{pmatrix},
\qquad 
\begin{pmatrix}
I & O
\\
O & -I
\end{pmatrix},
\\
\begin{pmatrix}
-I & O
\\
-2A & I
\end{pmatrix},
\quad
\begin{pmatrix}
I & -2A^{-1}
\\
O & -I
\end{pmatrix},
\qquad 
\begin{pmatrix}
(A+I)(A-I)^{-1} & 2 (I-A)^{-1}\\
2A(A-I)^{-1} & (I+A)(I-A)^{-1}
\end{pmatrix},
\end{gathered}
\end{equation}
respectively.

In this paper, we show that a natural extension of Theorem \ref{thm:3&sl2} to four mutually complementary subspaces leads to a geometric characterization of the $\boxtimes$-module $\G_A$ for any $A \in \A_n$.

\begin{thm}
\label{thm:4&tet}
\begin{enumerate}
\item Given any $A\in \A_n$, there exists a unique quadruple of  $n$-dimensional subspaces $\{U_i\}_{i\in \I}$ of $\G_A$ satisfying the following conditions:
\begin{description}
\item[(TET0)] $U_i\cap U_j=\{0\}$ for all distinct $i,j\in \I$.

\item[(TET1)] For any distinct $i,j \in \I$, 
$x_{ij}$ acts on $U_i$ and $U_j$ as $-1$ and $1$, respectively.
\end{description}

\item Let $U$ denote a $2n$-dimensional vector space containing four $n$-dimensional subspaces $\{U_i\}_{i\in \I}$ that satisfy {\rm \textbf{(TET0)}}. 
Then $U$ admits a unique $\boxtimes$-module structure satisfying {\rm \textbf{(TET1)}}. 
Moreover, there exists an $A\in \A_n$ such that the $\boxtimes$-module $U$ is isomorphic to $\G_A$. 
\end{enumerate}
\end{thm}

As a generalization of Theorem \ref{thm:Gn&bf}, the following result provides a geometric characterization for $\boxtimes$-invariant bilinear forms on $\G_A$.

\begin{thm}
\label{thm:GA&bf}
Let $A\in \A_n$ and let $\{U_i\}_{i\in \I}$ denote the unique quadruple of $n$-dimensional subspaces of $\G_A$ satisfying {\rm \textbf{(TET0)}} and {\rm \textbf{(TET1)}}. Then for any  bilinear form $\langle \cdot, \cdot \rangle$ on $\G_A$, the bilinear form $\langle \cdot, \cdot \rangle$ is $\boxtimes$-invariant if and only if 
$
\langle U_i, U_i\rangle=\{0\}$
for all $i\in \I$.
\end{thm}

We establish a dictionary between the representation theory of the family of $\boxtimes$-modules $\{\G_A\}_{A\in \A_n}$ and classical matrix theory.

\begin{thm}
\label{thm:GAiso}
For any $A,B\in \A_n$, the $\boxtimes$-module $\G_A$ is isomorphic to $\G_B$ if and only if the matrix $A$ is similar to $B$.
\end{thm}

\begin{thm}
\label{thm:GAirr}
For any $A\in \A_n$, the $\boxtimes$-module $\G_A$ is irreducible if and only if the characteristic polynomial of $A$ is irreducible. 
\end{thm}

Given any monic polynomial $p(t)$ with $\deg p\geq 1$, let $A_p$ denote the companion matrix of $p(t)$.
Note that $A_p\in \A_{\deg p}$ if and only if $p(0)\neq 0$ and $p(1)\neq 0$. In this case, by Theorem \ref{thm:GAirr}, the $\boxtimes$-module $\G_{A_p}$ is irreducible if and only if $p(t)$ is irreducible.

\begin{thm}
\label{thm:GAcs}
Let $A\in \A_n$ and suppose that the characteristic polynomial of $A$ is equal to
\begin{gather}
\label{dec_f(A)}
p_1(t)^{m_1} p_2(t)^{m_2}\cdots p_k(t)^{m_k},
\end{gather}
where $p_1,p_2,\ldots,p_k$ are mutually distinct monic irreducible polynomials and $m_1,m_2,\ldots,m_k$ are positive integers. 
Then the following statements are true:
\begin{enumerate}
\item The length of any composition series of $\G_A$ is $m_1+m_2+\cdots+m_k$.

\item For each $i\in \{1,2,\ldots,k\}$, the irreducible $\boxtimes$-module $\G_{A_{p_i}}$ occurs as a composition factor of any composition series of $\G_A$ with multiplicity $m_i$.

\item The $\boxtimes$-module $\G_A$ is completely reducible if and only if the minimal polynomial of $A$ is equal to 
$
p_1(t) p_2(t)\cdots p_k(t)$. 
\end{enumerate}
\end{thm}

For any Lie algebra $\g$ and any $\g$-module $U$, the left and right radicals of a $\g$-invariant bilinear form on $U$ are $\g$-submodules of $U$. Hence the nondegeneracy of every nonzero $\g$-invariant bilinear form on $U$ is necessary for $U$ to be irreducible. For the $\boxtimes$-modules $\G_A$, Theorem \ref{thm:GA&bf} together with the dictionary in Theorems \ref{thm:GAiso}--\ref{thm:GAcs} implies that this necessary condition is also sufficient.

\begin{thm}
\label{thm:GAirr&bf}
For any $A\in \A_n$, the $\boxtimes$-module $\G_A$ is irreducible if and only if every nonzero $\boxtimes$-invariant bilinear form on $\G_A$ is nondegenerate.
\end{thm}

The paper is organized as follows. 
In Section \ref{sec:3disjoint}, we study the $2n$-dimensional $\sl_2$-module $G_n$ from the perspective of three mutually complementary subspaces. 
Specifically, in Subsection \ref{subsec:3sub} we introduce bases associated with three mutually complementary subspaces and describe the transition matrices between them. 
In Subsection \ref{subsec:proofs_sl2} we prove Theorems \ref{thm:3&sl2} and \ref{thm:Gn&bf}. 
In Subsection \ref{subsec:submod_Gn} we study the $\sl_2$-submodules and quotient $\sl_2$-modules of $G_n$ along with the corresponding associated bases. 

In Section \ref{sec:4disjoint}, we extend our analysis to the $2n$-dimensional $\boxtimes$-modules $\G_A$ determined by four mutually complementary subspaces. 
In Subsection \ref{subsec:4sub} we classify the fourth mutually complementary subspaces via matrices in $\A_n$ and determine how these matrices transform under changes of associated bases. 
In Subsection \ref{subsec:proofs_tet1} we prove Theorems \ref{thm:4&tet}--\ref{thm:GAiso}. 
In Subsection \ref{subsec:submod_GA} we study the $\boxtimes$-submodules and quotient $\boxtimes$-modules of $\G_A$ and relate them to the similarity of $A$ to block matrices. 
Subsections \ref{subsec:proofs_tet2} and \ref{subsec:proofs_tet3} are devoted to the proofs of Theorems \ref{thm:GAirr} and \ref{thm:GAcs}, and of Theorem \ref{thm:GAirr&bf}, respectively. 
Finally, in Subsection \ref{subsec:sigma_bases} we describe the transitions among the associated bases for $\G_A$ arising from all permutations of the four mutually complementary subspaces.

\section{The $\sl_2$-module from three mutually complementary subspaces}\label{sec:3disjoint}

\subsection{Three mutually complementary subspaces}
\label{subsec:3sub}

Let $U$ denote a $2n$-dimensional vector space containing three $n$-dimensional subspaces $U_1,U_2,U_3$ that satisfy \textbf{(SL0)}. 
Clearly 
\begin{gather}
\label{U=Ui+Uj}
U=U_i\oplus U_j
\qquad \text{for any distinct $i,j\in\{1,2,3\}$}.
\end{gather}

Since $\dim U_2=n$, there exists a basis $\{v_i\}_{i=0}^{n-1}$ for $U_2$. Since $U=U_1\oplus U_3$ by \eqref{U=Ui+Uj}, for each $i\in\{0,1,\ldots,n-1\}$ there exist unique $u_i\in U_1$ and $u_{n+i}\in U_3$ such that 
$$
v_i=u_i+u_{n+i}.
$$ 
Suppose that there exist scalars $c_i\in \F$ for all $i\in\{0,1,\ldots,n-1\}$ satisfying 
$$
\sum_{i=0}^{n-1} c_i u_i=0.
$$ 
Then 
$$
\sum_{i=0}^{n-1} c_i v_i=\sum_{i=0}^{n-1} c_i (u_i+u_{n+i})=\sum_{i=0}^{n-1} c_i u_{n+i}.
$$
The left-hand side lies in $U_2$ while the right-hand side lies in $U_3$.
Since $U_2\cap U_3=\{0\}$ by \textbf{(SL0)}, it follows that 
$$
\sum_{i=0}^{n-1} c_i v_i=0.
$$
The linear independence of $\{v_i\}_{i=0}^{n-1}$ implies that $c_i=0$ for all $0\leq i\leq n-1$. Hence $\{u_i\}_{i=0}^{n-1}$ is linearly independent and thus forms a basis for $U_1$. A similar argument shows that $\{u_{n+i}\}_{i=0}^{n-1}$ is a basis for $U_3$. Therefore $\{u_i\}_{i=0}^{2n-1}$ is a basis for $U$.

In summary, if $U$ is a $2n$-dimensional vector space containing three $n$-dimensional subspaces $U_1,U_2,U_3$ that satisfy \textbf{(SL0)}, then there exists a basis $\{u_i\}_{i=0}^{2n-1}$ for $U$ satisfying the following properties:
\begin{description}
\item[(T1)] $\{u_i\}_{i=0}^{n-1}$ is a basis for $U_1$.

\item[(T2)] $\{u_i+u_{n+i}\}_{i=0}^{n-1}$ is a basis for $U_2$.

\item[(T3)] $\{u_{n+i}\}_{i=0}^{n-1}$ is a basis for $U_3$.
\end{description}
We refer to such a basis $\{u_i\}_{i=0}^{2n-1}$ as a {\it basis for $U$ associated with $U_1, U_2, U_3$}. Conversely, for any basis $\{u_i\}_{i=0}^{2n-1}$ for $U$, 
let $U_1, U_2, U_3$ be the $n$-dimensional subspaces of $U$ defined by \textbf{(T1)}--\textbf{(T3)}. 
Then $U_1, U_2, U_3$ satisfy condition \textbf{(SL0)}, and we refer to $U_1, U_2, U_3$ as the {\it $n$-dimensional subspaces of $U$ satisfying {\rm \textbf{(SL0)}} associated with $\{u_i\}_{i=0}^{2n-1}$}.

To describe the transition between two bases for $U$ associated with $U_1,U_2,U_3$, we first fix our convention for transition matrices. Let $V$ be a vector space with finite positive dimension $m$. Let $\{u_i\}_{i=0}^{m-1}$ and $\{v_i\}_{i=0}^{m-1}$ denote two bases for $V$. Recall that the {\it transition matrix from
$\{u_i\}_{i=0}^{m-1}$ to $\{v_i\}_{i=0}^{m-1}$} is the unique matrix $P \in \Mat_m$ satisfying
$$
v_i=\sum_{j=0}^{m-1}  P_{ji} u_j \qquad 
\text{for all $i\in\{0,1,\ldots,m-1\}$},
$$
and note that $P\in \GL_m$.

\begin{lem}
\label{lem:P}
Let $U$ be a $2n$-dimensional vector space containing three $n$-dimensional subspaces $U_1,U_2,U_3$ that satisfy {\rm\textbf{(SL0)}}.
Let $\{u_i\}_{i=0}^{2n-1}$ denote a  basis for $U$ associated with $U_1, U_2, U_3$. For any sequence $\{v_i\}_{i=0}^{2n-1}$ of vectors in $U$, the following conditions are equivalent:
\begin{enumerate}
\item $\{v_i\}_{i=0}^{2n-1}$ is a basis for $U$ associated with $U_1, U_2, U_3$.

\item There exists a matrix $P\in \GL_n$ such that
\begin{align}
v_i &=\sum_{j=0}^{n-1} P_{ji} u_j \qquad 
\text{for all $i\in\{0,1,\ldots,n-1\}$},
\label{id:wi}
\\
v_{n+i}&=\sum_{j=0}^{n-1} P_{ji} u_{n+j} \qquad 
\text{for all $i\in\{0,1,\ldots,n-1\}$}.
\label{id:wn+i}
\end{align}
\end{enumerate}
In particular, if {\rm (i)} and {\rm (ii)} hold, then the matrix $P$ is uniquely determined by \eqref{id:wi} or \eqref{id:wn+i}.
\end{lem}
\begin{proof}
(ii) $\Rightarrow$ (i): 
By \textbf{(T1)} and \textbf{(T3)}, condition (ii) implies that $\{v_i\}_{i=0}^{n-1}$ and $\{v_{n+i}\}_{i=0}^{n-1}$ are  bases for $U_1$ and $U_3$, respectively. Since $U=U_1\oplus U_3$ by \eqref{U=Ui+Uj}, it follows that $\{v_i\}_{i=0}^{2n-1}$ is a basis for $U$.

Adding \eqref{id:wi} and \eqref{id:wn+i} yields 
$$
v_i+v_{n+i}=\sum_{j=0}^{n-1} P_{ji}(u_j+u_{n+j})
\qquad 
\text{for all $i\in\{0,1,\ldots,n-1\}$}.
$$
Hence $\{v_i+v_{n+i}\}_{i=0}^{n-1}$ is a basis for $U_2$. The basis $\{v_i\}_{i=0}^{2n-1}$ satisfies conditions \textbf{(T1)}--\textbf{(T3)}, which establishes (i).

(i) $\Rightarrow$ (ii): 
By \textbf{(T2)}, $\{u_i+u_{n+i}\}_{i=0}^{n-1}$ is a basis for $U_2$ and condition (i) implies that $\{v_i+v_{n+i}\}_{i=0}^{n-1}$ is also a basis for $U_2$. Thus, there exists a matrix $P\in \GL_n$ such that 
\begin{align*}
v_i+v_{n+i}&=\sum_{j=0}^{n-1} P_{ji} (u_j+u_{n+j}) \qquad \text{for all $i\in\{0,1,\ldots,n-1\}$}.
\end{align*}
Rearranging terms yields
$$
v_i-\sum_{j=0}^{n-1} P_{ji} u_j=\sum_{j=0}^{n-1} P_{ji} u_{n+j}-v_{n+i}
\qquad 
\text{for all $i\in\{0,1,\ldots,n-1\}$}.
$$
By \textbf{(T1)} and \textbf{(T3)} along with condition (i), the left-hand side lies in $U_1$ while the right-hand side is in $U_3$. Since $U_1\cap U_3=\{0\}$ by \textbf{(SL0)}, both sides must equal zero. This yields \eqref{id:wi} and \eqref{id:wn+i}, which establishes (ii).

The uniqueness of $P$ follows directly from the unique transition matrix between the two bases for $U_1$ (or $U_3$).
\end{proof}

In what follows, when conditions (i) and (ii) of Lemma~\ref{lem:P} hold, we denote the matrix $P$ by 
$P_\alpha^\beta$, where $\alpha=\{u_i\}_{i=0}^{2n-1}$ and $\beta=\{v_i\}_{i=0}^{2n-1}$.

\subsection{Proofs of Theorems \ref{thm:3&sl2} and \ref{thm:Gn&bf}}
\label{subsec:proofs_sl2}

\begin{lem}
\label{lem1:3&sl2}
Let $U$ denote a $2n$-dimensional vector space. Let $U_1,U_2,U_3$ be $n$-dimensional subspaces of $U$.
 Then condition {\rm\textbf{(SL0)}} holds if and only if there exist three linear operators $\mathsf{x},\mathsf{y},\mathsf{z}$ on $U$ satisfying the following conditions:
\begin{description}
\item[(SL1${}^\prime$)]  $\mathsf{x}$ acts on $U_1$ and $U_2$ as $-1$ and $1$, respectively.

\item[(SL2${}^\prime$)] $\mathsf{y}$ acts on $U_2$ and $U_3$ as $-1$ and $1$, respectively.

\item[(SL3${}^\prime$)] $\mathsf{z}$ acts on $U_3$ and $U_1$ as $-1$ and $1$, respectively.
\end{description}
Moreover, if the equivalent statements hold then the linear operators $\mathsf{x},\mathsf{y},\mathsf{z}$ on $U$ satisfying {\rm \textbf{(SL1${}^\prime$)}--\textbf{(SL3${}^\prime$)}} are unique.
\end{lem}
\begin{proof}
($\Rightarrow$): Recall that \eqref{U=Ui+Uj} holds by \textbf{(SL0)} and the fact that $\dim U=2\dim U_i$ for all $i\in\{1,2,3\}$. 
The existence and uniqueness of the linear operators $\mathsf{x},\mathsf{y},\mathsf{z}$ follow directly from \eqref{U=Ui+Uj}.

($\Leftarrow$): As $\mathrm{char}\,\F\neq 2$, conditions \textbf{(SL1${}^\prime$)}--\textbf{(SL3${}^\prime$)} imply that 	 $U_1\cap U_2=\{0\}$, $U_2\cap U_3=\{0\}$ and $U_3\cap U_1=\{0\}$ respectively, which constitute condition \textbf{(SL0)}. 
\end{proof}

\begin{lem}
\label{lem2:3&sl2}
Let $U$ denote a $2n$-dimensional vector space containing three $n$-dimensional subspaces $U_1,U_2,U_3$ that satisfy {\rm\textbf{(SL0)}}. Let $\mathsf{x},\mathsf{y},\mathsf{z}$ denote the linear operators on $U$ satisfying {\rm \textbf{(SL1${}^\prime$)}--\textbf{(SL3${}^\prime$)}}.  
Suppose that $\alpha$ is a basis for $U$ and $[\mathsf{x}],[\mathsf{y}],[\mathsf{z}]$ denote the matrices representing $\mathsf{x},\mathsf{y},\mathsf{z}$ with respect to $\alpha$, respectively. 
Then the following conditions are equivalent:
\begin{enumerate}
\item $\alpha$ is a basis for $U$ associated with $U_1,U_2,U_3$. 

\item $[\mathsf{x}],[\mathsf{y}],[\mathsf{z}]$ are the matrices given in \eqref{xyzonG}.

\item  $[\mathsf{x}],[\mathsf{y}],[\mathsf{z}]$ satisfy the system of $2\times 2$ block matrix equations with $n\times n$ blocks:
\begin{gather}
\label{xonG}
[\mathsf{x}]
\cdot \begin{pmatrix}
I &I
\\
O &I
\end{pmatrix}
=
\begin{pmatrix}
-I &I
\\
O &I
\end{pmatrix},
\\
\label{yonG}
[\mathsf{y}]
\cdot \begin{pmatrix}
I &O
\\
I &I
\end{pmatrix}
=
\begin{pmatrix}
-I &O
\\
-I &I
\end{pmatrix},
\\
\label{zonG}
[\mathsf{z}]
\cdot \begin{pmatrix}
O &I
\\
I &O
\end{pmatrix}
=
\begin{pmatrix}
O &I
\\
-I &O
\end{pmatrix}.
\end{gather}
\end{enumerate}
\end{lem}
\begin{proof}
(i) $\Leftrightarrow$ (iii): By \textbf{(T1)}--\textbf{(T3)}, condition (i) holds if and only if the bases for $U_1, U_2, U_3$ are represented relative to $\alpha$ by the columns of 
$$
\begin{pmatrix} I \\ O \end{pmatrix}, 
\qquad 
\begin{pmatrix} I \\ I \end{pmatrix}, 
\qquad 
\begin{pmatrix} O \\ I \end{pmatrix},
$$ 
respectively. Combining this with \textbf{(SL1${}^\prime$)}--\textbf{(SL3${}^\prime$)} yields the equivalence with (iii).

(ii) $\Leftrightarrow$ (iii):  The matrices multiplied on the right of $[\mathsf{x}],[\mathsf{y}],[\mathsf{z}]$ in \eqref{xonG}--\eqref{zonG} are all invertible. Right-multiplying both sides by their inverses directly recovers the matrices in \eqref{xyzonG}.
\end{proof}

With the preliminary results in place, we now proceed to the proof of Theorem \ref{thm:3&sl2}.

\begin{proof}[Proof of Theorem \ref{thm:3&sl2}(i)]
(Existence): Let $\{u_i\}_{i=0}^{2n-1}$ be a basis for $G_n$ with respect to which the actions of $x,y,z$ on $G_n$ are represented by the matrices in \eqref{xyzonG}. Let $U_1,U_2,U_3$ be the $n$-dimensional subspaces of $G_n$ satisfying \textbf{(SL0)} associated with $\{u_i\}_{i=0}^{2n-1}$. 
By Lemma \ref{lem1:3&sl2}, there exist unique linear operators $\mathsf{x},\mathsf{y},\mathsf{z}$ on $G_n$ satisfying \textbf{(SL1${}^\prime$)}--\textbf{(SL3${}^\prime$)}. 
According to Lemma \ref{lem2:3&sl2}, the actions of $x,y,z$ on $G_n$ coincide with $\mathsf{x},\mathsf{y},\mathsf{z}$, respectively. Consequently, $U_1,U_2,U_3$ satisfy \textbf{(SL1)}--\textbf{(SL3)}. This establishes existence.

(Uniqueness): 
Let $U_1,U_2,U_3$ be any $n$-dimensional subspaces of $G_n$ satisfying \textbf{(SL0)}--\textbf{(SL3)}. 
By \textbf{(SL0)} and since $\dim G_n=2\dim U_i$ for all $i\in \{1,2,3\}$, we have $G_n=U_i\oplus U_j$ for all distinct $i,j\in \{1,2,3\}$. 
Since ${\rm char}\,\F\neq 2$, it follows from \textbf{(SL1)}--\textbf{(SL3)} that $U_1,U_2,U_3$ are the eigenspaces of $x,y,z$ on $G_n$ corresponding to eigenvalue $-1$, respectively.
This establishes uniqueness.
\end{proof}

\begin{proof}[Proof of Theorem \ref{thm:3&sl2}(ii)]
(Existence): Let $U$ be a $2n$-dimensional vector space  containing three $n$-dimensional subspaces $U_1,U_2,U_3$ that satisfy \textbf{(SL0)}.  
By Lemma \ref{lem1:3&sl2}, there exist linear operators $\mathsf{x},\mathsf{y},\mathsf{z}$ on $U$ satisfying \textbf{(SL1${}^\prime$)}--\textbf{(SL3${}^\prime$)}. 
By Lemma \ref{lem2:3&sl2}, $U$ admits an $\sl_2$-module structure isomorphic to $G_n$, under which the basis elements $x,y,z$ of $\sl_2$ act on $U$ as $\mathsf{x},\mathsf{y},\mathsf{z}$, respectively.  Consequently, the $\sl_2$-module $U$ satisfies \textbf{(SL1)}--\textbf{(SL3)}. This establishes existence.

(Uniqueness): 
Let $U$ be a $2n$-dimensional $\mathfrak{sl}_2$-module containing three $n$-dimensional subspaces $U_1,U_2,U_3$ that satisfy \textbf{(SL0)}--\textbf{(SL3)}. Then the actions of the basis elements $x,y,z$ of $\sl_2$ on $U$ coincide with the unique linear operators $\mathsf{x},\mathsf{y},\mathsf{z}$ on $U$ provided by Lemma \ref{lem1:3&sl2}, respectively. This establishes uniqueness.
\end{proof}

\begin{lem}
\label{lem:123_uniqueness}
Let $U$ denote a $2n$-dimensional $\sl_2$-module. Then the following conditions are equivalent:
\begin{enumerate}
\item  $U$ is isomorphic to $G_n$.

\item  There exists a triple of $n$-dimensional subspaces $U_1,U_2,U_3$ of $U$ satisfying {\rm \textbf{(SL0)}--\textbf{(SL3)}}. 
\end{enumerate}
\end{lem}
\begin{proof}
(i) $\Rightarrow$ (ii): Immediate from Theorem \ref{thm:3&sl2}(i).

(ii) $\Rightarrow$ (i): Immediate from Theorem \ref{thm:3&sl2}(ii).
\end{proof}

\begin{lem}
\label{lem:123basis_criterion}
Let $U$ denote a $2n$-dimensional $\sl_2$-module containing three $n$-dimensional subspaces $U_1,U_2,U_3$ that satisfy {\rm \textbf{(SL0)}--\textbf{(SL3)}}. For any basis $\alpha$ for $U$ the following conditions are equivalent:
\begin{enumerate}
\item $\alpha$ is a basis for $U$ associated with $U_1,U_2,U_3$.

\item The matrices representing $x,y,z$ on $U$ with respect to $\alpha$ are the matrices given in \eqref{xyzonG}.
\end{enumerate}
\end{lem}
\begin{proof}
Immediate from Lemma \ref{lem2:3&sl2}.
\end{proof}

\begin{proof}[Proof of Theorem \ref{thm:Gn&bf}]
($\Rightarrow$): 
Suppose that $\langle \cdot , \cdot \rangle$ is an $\sl_2$-invariant bilinear form on $G_n$. 
Let $u,v\in U_1$ be given. Condition \textbf{(SL3)} implies that $z u=u$ and $z v = v$. Then 
\begin{gather*}
2\langle u, v\rangle= \langle zu, v\rangle + \langle u, zv\rangle=0.
\end{gather*}
Since $\mathrm{char}\,\F \neq 2$, it follows that $\langle u, v\rangle = 0$ for all $u,v\in U_1$. This shows that $\langle U_1, U_1 \rangle=\{0\}$. Similar arguments yield $\langle U_2, U_2 \rangle=\{0\}$ and $\langle U_3, U_3 \rangle=\{0\}$.

($\Leftarrow$): 
Suppose that $\langle U_i, U_i \rangle=\{0\}$ for all $i\in \{1,2,3\}$. 
Let $u,v\in G_n$ be given. Since $U_1\oplus U_2=G_n$, there exist unique $u_1,v_1\in U_1$ and $u_2,v_2\in U_2$ such that $u=u_1+u_2$ and $v=v_1+v_2$. Condition \textbf{(SL1)} implies that $x u_1=-u_1$, $x v_1 = -v_1$, $xu_2=u_2$, and  $xv_2=v_2$. Then 
\begin{align*}
\langle xu, v\rangle + \langle u, xv\rangle
&=\langle u_2-u_1, v_1+v_2\rangle
+\langle u_1+u_2, v_2-v_1\rangle 
\\
&=2 \langle u_2, v_2\rangle-2\langle u_1, v_1\rangle
\qquad \text{(by bilinearity)}
\\
&=0 \qquad \text{(since $\langle U_1, U_1\rangle=\{0\}$ and $\langle U_2, U_2\rangle=\{0\}$)}.
\end{align*}
This shows that $\langle xu, v\rangle + \langle u, xv\rangle=0$ for all $u,v\in G_n$. Similar arguments show that the same equality holds when $x$ is replaced by $y$ or $z$. Since $\sl_2$ is spanned by $x,y,z$, it follows that $\langle \cdot, \cdot \rangle$ is $\sl_2$-invariant.
\end{proof}

\subsection{$\sl_2$-submodules and quotient $\sl_2$-modules of $G_n$}
\label{subsec:submod_Gn} 

Recall that for any integer $n\geq 1$, the $\sl_2$-module $G_n$ is isomorphic to a direct sum of $n$ copies of the irreducible $\sl_2$-module $G_1$.

\begin{prop}
\label{prop:submodule_Gn}
Let $U_1,U_2,U_3$ denote the $n$-dimensional subspaces of $G_n$ satisfying {\rm \textbf{(SL0)}--\textbf{(SL3)}.} 
For any nonzero proper subspace $V$ of $G_n$, the following conditions are equivalent:
\begin{enumerate}
\item $V$ is an $\sl_2$-submodule of $G_n$.

\item $\dim V=2 \dim {U_i\cap V}$ for all $i\in\{1,2,3\}$.

\item $\dim G_n/V=2\dim (U_i+V)/V$ for all $i\in \{1,2,3\}$. 
\end{enumerate}
Furthermore, if the equivalent conditions {\rm (i)--(iii)} hold, 
then there exists an integer $m$ with $1\leq m\leq n-1$ such that the following statements are true:
\begin{enumerate}
\item[{\rm (a)}] $V$ is isomorphic to $G_m$.

\item[{\rm (b)}] $U_1\cap V, U_2\cap V, U_3\cap V$ are the $m$-dimensional subspaces of $V$ satisfying {\rm \textbf{(SL0)}--\textbf{(SL3)}.} 

\item[{\rm (c)}] $G_n/V$ is isomorphic to $G_{n-m}$.

\item[{\rm (d)}] $(U_1+V)/V, (U_2+V)/V, (U_3+V)/V$ are the $(n-m)$-dimensional subspaces of $G_n/V$ satisfying {\rm \textbf{(SL0)}--\textbf{(SL3)}.} 
\end{enumerate}
\end{prop}
\begin{proof}
We write $V_i=U_i\cap V$ for all $i\in\{1,2,3\}$. By \textbf{(SL0)} it is clear that $V_i\cap V_j=\{0\}$ for all distinct $i,j\in \{1,2,3\}$.

(i) $\Rightarrow$ (ii):  
By (i), there exists an integer $m$ with $1\leq m\leq n-1$ such that $V$ is isomorphic to a direct sum of $m$ copies of the irreducible $\sl_2$-module $G_1$. In other words, the $\sl_2$-module $V$  is isomorphic to $G_m$.
By Lemma \ref{lem:123_uniqueness}, there exists a triple of $m$-dimensional subspaces $W_1,W_2,W_3$ of $V$ satisfying \textbf{(SL0)}--\textbf{(SL3)}. 
By \textbf{(SL1)}--\textbf{(SL3)}, it follows that $W_i\subseteq V_i$ for all $i\in \{1,2,3\}$. 
In particular, $\dim V_i\geq m$ for all $i\in \{1,2,3\}$. 
Since $V_i\cap V_j=\{0\}$ for all distinct $i,j\in \{1,2,3\}$ and $\dim V=2m$, we have $\dim V_i+\dim V_j\leq 2m$ for all distinct $i,j\in \{1,2,3\}$. 
Consequently, $\dim V_i=m$ for all $i\in \{1,2,3\}$ and condition (ii) follows.

(ii) $\Leftrightarrow$ (iii): This follows immediately from the vector space isomorphism between $(U_i+V)/V$ and $U_i/V_i$  for any $i\in \{1,2,3\}$ and the fact that $\dim G_n=2\dim U_i$ for any $i\in \{1,2,3\}$.

(ii) $\Rightarrow$ (i): 
Since $V_i\cap V_j=\{0\}$ for all distinct $i,j\in \{1,2,3\}$ and by (ii), it follows that 
$$
\dim(V_i + V_j) = \dim V_i + \dim V_j = \dim V.
$$ 
Hence $V = V_i \oplus V_j$ for all distinct $i,j\in \{1,2,3\}$.
By \textbf{(SL1)} the element $x$ acts on $V_1$ and $V_2$ as scalar multiplication by $-1$ and $1$, respectively. Combined with $V=V_1\oplus V_2$, this yields that $V$ is invariant under $x$. By similar arguments, $V$ is invariant under $y$ and $z$. Since $\sl_2$ is spanned by $x,y,z$, condition (i) follows.

Suppose that conditions (i)--(iii) hold. As established in the proof of (i) $\Rightarrow$ (ii), there exists an integer $m$ with $1\leq m\leq n-1$ satisfying statements (a) and (b). 
Since the subspaces $U_1,U_2,U_3$ of $G_n$ satisfy \textbf{(SL1)}--\textbf{(SL3)}, the subspaces $(U_1+V)/V, (U_2+V)/V, (U_3+V)/V$ of $G_n/V$ satisfy \textbf{(SL1)}--\textbf{(SL3)}. Since $\mathrm{char}\,\F\neq 2$, they also satisfy \textbf{(SL0)}. 
Note that $\dim G_n/V=2(n-m)$. By (iii), each of $(U_1+V)/V$, $(U_2+V)/V$, $(U_3+V)/V$ has dimension $n-m$. 
Condition (d) follows. 
By Lemma \ref{lem:123_uniqueness}, condition (c) follows.
\end{proof}

\begin{lem}
\label{lem:submodule&123basis_Gn}
Let $U_1,U_2,U_3$ denote the $n$-dimensional subspaces of $G_n$ satisfying {\rm \textbf{(SL0)}--\textbf{(SL3)}}. 
Let $m$ be an integer with $1\leq m\leq n-1$.
Suppose that $G_n$ is a direct sum of two $\sl_2$-submodules $V$ and $W$ isomorphic to $G_m$ and $G_{n-m}$, respectively.
Let $\{v_i\}_{i=0}^{2m-1}$ be a basis for $V$ associated with $U_1\cap V$, $U_2\cap V$, $U_3\cap V$, and $\{w_i\}_{i=0}^{2(n-m)-1}$ be a basis for $W$ associated with $U_1\cap W$, $U_2\cap W$, $U_3\cap W$. Then the following statements are true:
\begin{enumerate}
\item 
The following sequence 
\begin{equation}\label{V+W=123basis}
\begin{gathered} 
v_0,v_1,\ldots,v_{m-1}, w_0,w_1,\ldots,w_{n-m-1},
\\
v_{m},v_{m+1},\ldots,v_{2m-1}, w_{n-m}, w_{n-m+1},\ldots, w_{2(n-m)-1}
\end{gathered} 
\end{equation}
is a basis for $G_n$ associated with $U_1,U_2,U_3$.

\item $\{v_i+W\}_{i=0}^{2m-1}$ is a basis for $G_n/W$ associated with $(U_1+W)/W$, $(U_2+W)/W$, $(U_3+W)/W$.

\item $\{w_i+V\}_{i=0}^{2(n-m)-1}$ is a basis for $G_n/V$ associated with $(U_1+V)/V$, $(U_2+V)/V$, $(U_3+V)/V$. 
\end{enumerate}
\end{lem}
\begin{proof}
Routine verification shows that the sequences in (i)--(iii) satisfy  conditions \textbf{(T1)}--\textbf{(T3)}.
\end{proof}

\section{The $\boxtimes$-module from four mutually complementary subspaces}\label{sec:4disjoint}

\subsection{Classification of fourth mutually complementary subspaces}
\label{subsec:4sub} 

Let $U$ denote a $2n$-dimensional vector space containing three $n$-dimensional subspaces $U_1,U_2,U_3$ that satisfy \textbf{(SL0)}. 
Recall that the set $\A_n$ consists of all $n\times n$ matrices $A$ with $A,A-I\in \GL_n$.
Define $\U_n$ to be the set of all $n$-dimensional subspaces $U_0$ of $U$ satisfying 
\begin{gather}
\label{U0i=0}
U_0\cap U_i=\{0\}  \qquad\hbox{for all $i\in \{1,2,3\}$}.
\end{gather}
Equivalently, $U_0\in \U_n$ if and only if $U_0$ is a subspace of $U$ satisfying 
\begin{gather}
\label{U=U0+Ui}
U=U_0\oplus U_i
\qquad 
\hbox{for all $i\in \{1,2,3\}$}.
\end{gather}
We shall see that $\U_n$ is classified by $\A_n$.

Let $\alpha=\{u_i\}_{i=0}^{2n-1}$ be a basis for $U$ associated with $U_1,U_2,U_3$. Let $i\in \{0,1,\ldots,n-1\}$ be given. 
Since $U=U_0\oplus U_3$ by \eqref{U=U0+Ui}, there exist unique $v_i\in U_0$ and $w_i\in U_3$ such that $u_i=v_i-w_i$. Rearranging terms gives 
$$
v_i=u_i+w_i.
$$
By \textbf{(T3)} there exist unique coefficients $A_\alpha(U_0)_{ji}\in \F$ for all $j\in \{0,1,\ldots,n-1\}$ such that 
$$
w_i=\sum_{j=0}^{n-1} A_\alpha(U_0)_{ji} u_{n+j}.
$$
It follows that 
\begin{gather}
\label{U0basis}
v_i=u_i+\sum_{j=0}^{n-1} A_\alpha(U_0)_{ji} u_{n+j}.
\end{gather}
We identify $A_\alpha(U_0)$ with the $n\times n$ matrix whose $(j,i)$-entry is $A_\alpha(U_0)_{ji}$. 
Since $U_0\cap U_3=\{0\}$ by \eqref{U0i=0}, the matrix $A_\alpha(U_0)$ can also be characterized as the unique $n\times n$ matrix for which the right-hand side of \eqref{U0basis} lies in $U_0$ for all $i\in \{0,1,\ldots,n-1\}$. 
This gives a map 
$$
A_\alpha:\U_n\to \Mat_n.
$$ 
The linear independence of $\{u_i\}_{i=0}^{2n-1}$ implies that of $\{v_i\}_{i=0}^{n-1}$.
Since $\dim U_0=n$, the linearly independent vectors  $\{v_i\}_{i=0}^{n-1}$ give a basis for $U_0$. Since a subspace is uniquely determined by any of its bases, the map $A_\alpha$ is injective.

\begin{thm}
\label{thm:Phi}
Let $U$ denote a $2n$-dimensional vector space containing three $n$-dimensional subspaces $U_1,U_2,U_3$ that satisfy {\rm\textbf{(SL0)}}. 
Let $\alpha$ denote a basis for $U$ associated with $U_1,U_2,U_3$. Then 
$$
\mathrm{Im}\, A_\alpha=\A_n.
$$
In particular $A_\alpha:\U_n\to \A_n$ is bijective.
\end{thm}
\begin{proof}
We write $\alpha=\{u_i\}_{i=0}^{2n-1}$. 

($\subseteq$): Pick any $U_0\in \U_n$. 
Let $\{v_i\}_{i=0}^{n-1}$ be the vectors in $U_0$ given by  \eqref{U0basis}. As shown above, $\{v_i\}_{i=0}^{n-1}$ is a basis for $U_0$.
To establish the inclusion, it suffices to show that $A_\alpha(U_0)$ and $A_\alpha(U_0)-I$ are invertible.

To see that $A_\alpha(U_0)$ is invertible,  let $e \in \F^n$ be a vector satisfying $A_\alpha(U_0) e = 0$. We shall show that $e= 0$. 
Consider the vectors
$$
u=\sum_{i=0}^{n-1} e_i u_i
\quad\hbox{and}\quad
v=\sum_{i=0}^{n-1} e_i v_i.
$$
A direct calculation yields 
\begin{align*}
v
&= \sum_{i=0}^{n-1} e_i \left(u_i+\sum_{j=0}^{n-1} A_\alpha(U_0)_{ji} u_{n+j}\right) 
\\
&= \sum_{i=0}^{n-1} e_i u_i + \sum_{j=0}^{n-1} \left( \sum_{i=0}^{n-1} A_\alpha(U_0)_{ji} e_i \right) u_{n+j} 
\\
&= \sum_{i=0}^{n-1} e_i u_i + \sum_{j=0}^{n-1} (A_\alpha(U_0) e)_j u_{n+j} 
\\
&= \sum_{i=0}^{n-1} e_i u_i \qquad \hbox{(since $A_\alpha(U_0) e= 0$)} 
\\
&= u.
\end{align*}
By \textbf{(T1)} the vector $u$ lies in $U_1$. Since $\{v_i\}_{i=0}^{n-1}$ is a basis for $U_0$, the vector $v$ is in $U_0$.
Hence $u\in U_0 \cap U_1$. Since $U_0\cap U_1=\{0\}$ by  \eqref{U0i=0}, it follows that $u=0$ and therefore $e=0$.

To see that $A_\alpha(U_0)-I$ is invertible, let $e \in \F^n$ be a vector satisfying $A_\alpha(U_0) e = e$. We shall show that $e= 0$. 
Consider the vectors
$$
u=\sum_{i=0}^{n-1} e_i (u_i+u_{n+i})
\quad\hbox{and}\quad
v=\sum_{i=0}^{n-1} e_i v_i.
$$
By an argument similar to the above with $A_\alpha(U_0) e = e$, we obtain $v = u$. 
By \textbf{(T2)} the vector $u$ lies in $U_2$. Since $\{v_i\}_{i=0}^{n-1}$ is a basis for $U_0$, the vector $v$ is in $U_0$.
Hence $u\in U_0\cap U_2$. Since $U_0\cap U_2=\{0\}$ by \eqref{U0i=0}, it follows that $u=0$ and therefore $e=0$.

($\supseteq$): Pick any $A\in \A_n$. Let $U_0$ denote the subspace of $U$ spanned by the vectors
$$
v_i=u_i+\sum_{j=0}^{n-1} A_{ji} u_{n+j} 
\qquad 
\text{for all $i\in \{0,1,\ldots,n-1\}$}.
$$
Since the vectors $\{v_i\}_{i=0}^{n-1}$ are linearly independent by the linear independence of $\{u_i\}_{i=0}^{2n-1}$, it follows that $\{v_i\}_{i=0}^{n-1}$ is a basis for $U_0$. In particular $\dim U_0=n$. To establish this inclusion, it remains to show that condition \eqref{U0i=0} holds.

First, we show that $U_0\cap U_3=\{0\}$. 
Pick any $u\in U_0\cap U_3$. By \textbf{(T3)} there exist scalars $c_i\in \F$ for all $i\in \{0,1,\ldots,n-1\}$ such that 
\begin{gather}
\label{e1:U0U3}
u=\sum_{i=0}^{n-1} c_i u_{n+i}.
\end{gather}
Since $\{v_i\}_{i=0}^{n-1}$ is a basis for $U_0$, there exist scalars $e_i\in \F$ for all $i\in \{0,1,\ldots,n-1\}$ such that 
\begin{gather}
\label{e2:U0U3}
u=\sum_{i=0}^{n-1} e_i v_i
=\sum_{i=0}^{n-1} e_i  u_i+
\sum_{j=0}^{n-1}
\left(
\sum_{i=0}^{n-1}
A_{ji} e_i  
\right)
u_{n+j}.
\end{gather}
Equating \eqref{e1:U0U3} and \eqref{e2:U0U3}, the linear independence of $\{u_i\}_{i=0}^{2n-1}$ implies that $e_i=0$  for all $i\in \{0,1,\ldots,n-1\}$. Therefore $u=0$, yielding $U_0\cap U_3=\{0\}$.

Secondly, we show that $U_0\cap U_1=\{0\}$. Pick any $u\in U_0\cap U_1$. By \textbf{(T1)} there exist scalars $c_i\in \F$ for all $i\in \{0,1,\ldots,n-1\}$ such that 
\begin{gather}
\label{e1:U0U1}
u=\sum_{i=0}^{n-1} c_i u_i.
\end{gather}
Since $\{v_i\}_{i=0}^{n-1}$ is a basis for $U_0$, there exist scalars $e_i\in \F$ for all $i\in \{0,1,\ldots,n-1\}$ such that 
\begin{gather}
\label{e2:U0U1}
u=\sum_{i=0}^{n-1} e_i v_i
=\sum_{i=0}^{n-1} e_i u_i+
\sum_{j=0}^{n-1}
\left(
\sum_{i=0}^{n-1}
A_{ji}e_i
\right) 
u_{n+j}.
\end{gather}
Equating \eqref{e1:U0U1} and \eqref{e2:U0U1}, the linear independence of $\{u_i\}_{i=0}^{2n-1}$ implies that $c_i=e_i$ for all $i\in \{0,1,\ldots,n-1\}$ and 
$$
\sum_{i=0}^{n-1}
A_{ji}e_i=0 
\qquad 
\text{for all $j\in \{0,1,\ldots,n-1\}$}.
$$
The latter implies that $Ae=0$.
Since $A$ is invertible, it follows that $e_i=0$ for all $i\in \{0,1,\ldots,n-1\}$. Therefore $u=0$, yielding $U_0\cap U_1=\{0\}$.

Thirdly, we show that $U_0\cap U_2=\{0\}$. Pick any $u\in U_0\cap U_2$. By \textbf{(T2)} there exist scalars $c_i\in \F$ for all $i\in \{0,1,\ldots,n-1\}$ such that 
\begin{gather}
\label{e1:U0U2}
u=\sum_{i=0}^{n-1} c_i (u_i+u_{n+i}).
\end{gather}
Since $\{v_i\}_{i=0}^{n-1}$ is a basis for $U_0$, there exist scalars $e_i \in \F$ for all $i\in \{0,1,\ldots,n-1\}$ such that 
\begin{gather}
\label{e2:U0U2}
u=\sum_{i=0}^{n-1} e_i  v_i
=\sum_{i=0}^{n-1} e_i  u_i+
\sum_{j=0}^{n-1}
\left(
\sum_{i=0}^{n-1}A_{ji} e_i 
\right) u_{n+j}.
\end{gather}
Equating \eqref{e1:U0U2} and \eqref{e2:U0U2}, the linear independence of $\{u_i\}_{i=0}^{2n-1}$ implies that $c_i=e_i$ for all $i\in \{0,1,\ldots,n-1\}$ and 
$$
\sum_{i=0}^{n-1}A_{ji} e_i =c_j
\qquad 
\text{for all $j\in \{0,1,\ldots,n-1\}$}.
$$
It follows that $Ae=e$, which means $(A-I)e=0$.
Since $A-I$ is invertible, it follows that $e_i=0$ for all $i\in \{0,1,\ldots,n-1\}$. Therefore $u=0$, yielding $U_0\cap U_2=\{0\}$. 
This completes the proof.
\end{proof}

Note that $\A_n$ is closed under matrix similarity.

\begin{prop}
\label{prop:Phialpha<->beta}
Let $U$ denote a $2n$-dimensional vector space containing three $n$-dimensional subspaces $U_1,U_2,U_3$ that satisfy {\rm \textbf{(SL0)}}. 
Let $\alpha$ and $\beta$ denote two bases for $U$ associated with $U_1,U_2,U_3$. Then 
\begin{gather*}
A_\beta(U_0)=(P_\alpha^\beta)^{-1} A_\alpha(U_0)P_\alpha^\beta
\qquad 
\hbox{for all $U_0\in \U_n$}. 
\end{gather*}
\end{prop}
\begin{proof}
Let $\alpha=\{u_i\}_{i=0}^{2n-1}$ and $\beta=\{v_i\}_{i=0}^{2n-1}$. Fix $U_0\in \U_n$ and write $P=P_\alpha^\beta$ and $A=A_\alpha(U_0)$ for simplicity.
To prove the proposition, it suffices to show that
\begin{align}
\label{Phi_beta}
v_i+\sum_{j=0}^{n-1} (P^{-1} A P)_{ji} v_{n+j}\in U_0
\qquad 
\text{for all $i\in\{0,1,\ldots,n-1\}$}.
\end{align}

Let $i\in\{0,1,\ldots,n-1\}$ be given. By Lemma \ref{lem:P} the vector in \eqref{Phi_beta} equals
$$
\sum_{j=0}^{n-1} P_{ji}u_j
+
\sum_{j=0}^{n-1} (P^{-1} A P)_{ji} 
\left(
\sum_{k=0}^{n-1} P_{kj} u_{n+k}\right).
$$
Rearranging the summation in the second term yields
\begin{align*}
\sum_{j=0}^{n-1} P_{ji}u_j
+\sum_{k=0}^{n-1} 
(P P^{-1} A P)_{ki}  u_{n+k}
=\sum_{j=0}^{n-1} P_{ji}u_j
+\sum_{k=0}^{n-1} 
(A P)_{ki}  u_{n+k}.
\end{align*}
Expanding the matrix entry $(A P)_{ki}$, we obtain
\begin{align*}
\sum_{j=0}^{n-1} P_{ji}u_j
+\sum_{k=0}^{n-1} 
\left(\sum_{j=0}^{n-1}A_{kj} P_{ji} \right) u_{n+k}
&=
\sum_{j=0}^{n-1} P_{ji}u_j
+\sum_{j=0}^{n-1} 
P_{ji}
\sum_{k=0}^{n-1} 
A_{kj}  u_{n+k}
\\
&=
\sum_{j=0}^{n-1} P_{ji}
\left(u_j
+
\sum_{k=0}^{n-1} 
A_{kj}  u_{n+k}
\right).
\end{align*}
Since $A_\alpha(U_0)=A$, the vector inside the parentheses belongs to $U_0$. Consequently, \eqref{Phi_beta} holds.
\end{proof}

\subsection{Proofs of Theorems \ref{thm:4&tet}, \ref{thm:GA&bf} and \ref{thm:GAiso}}\label{subsec:proofs_tet1} 

\begin{lem}
\label{lem1:4&tet}
Let $U$ denote a $2n$-dimensional vector space. Let $\{U_i\}_{i\in \I}$ denote four $n$-dimensional subspaces of $U$. Then {\rm \textbf{(TET0)}} holds if and only if there exist linear operators $\mathsf{x}_{ij}$ on $U$ for all distinct $i,j\in \I$ satisfying the following conditions:
\begin{description}
\item[(TET1${}^\prime$)] For any distinct $i,j\in \I$, $\mathsf{x}_{ij}$ acts on $U_i$ and $U_j$ as $-1$ and $1$, respectively.
\end{description}
Moreover, if the equivalent statements hold, then the linear operators $\mathsf{x}_{ij}$ on $U$ for all distinct $i,j\in \I$ satisfying {\rm \textbf{(TET1${}^\prime$)}} are unique.
\end{lem}
\begin{proof}
($\Rightarrow$): Recall that \eqref{U=Ui+Uj} and \eqref{U=U0+Ui} hold by \textbf{(TET0)} and the fact that $\dim U=2\dim U_i$ for all $i\in \I$. The existence and uniqueness of the linear operators $\mathsf{x}_{ij}$ for all distinct $i,j\in \I$ follow directly from \eqref{U=Ui+Uj} and \eqref{U=U0+Ui}.

($\Leftarrow$): For any distinct $i,j\in \I$, condition \textbf{(TET1${}^\prime$)} together with ${\rm char}\,\F\neq 2$ implies that $U_i\cap U_j=\{0\}$. Thus condition \textbf{(TET0)} holds.
\end{proof}

\begin{lem}
\label{lem2:4&tet}
Let $U$ denote a $2n$-dimensional vector space containing  four $n$-dimensional subspaces $\{U_i\}_{i\in \I}$ that satisfy {\rm \textbf{(TET0)}}. For any distinct $i,j\in \I$, let $\mathsf{x}_{ij}$ denote the linear operator on $U$ satisfying {\rm \textbf{(TET1${}^\prime$)}}. Suppose that $\alpha$ is a basis for $U$ and $[\mathsf{x}_{ij}]$ denotes the matrix representing $\mathsf{x}_{ij}$ with respect to $\alpha$ for any distinct $i,j\in \I$. For any $A\in \A_n$ the following conditions are equivalent:
\begin{enumerate}
\item $\alpha$ is a basis for $U$ associated with $U_1,U_2,U_3$ and $A_\alpha(U_0)=A$.

\item $[\mathsf{x}_{12}]$, $[\mathsf{x}_{23}]$, $[\mathsf{x}_{31}]$, $[\mathsf{x}_{03}]$, $[\mathsf{x}_{01}]$, $[\mathsf{x}_{02}]$ are the matrices given in \eqref{xijonGA}.

\item $[\mathsf{x}_{12}]$, $[\mathsf{x}_{23}]$, $[\mathsf{x}_{31}]$, $[\mathsf{x}_{03}]$, $[\mathsf{x}_{01}]$, $[\mathsf{x}_{02}]$ satisfy the system of $2\times 2$ block matrix equations with $n\times n$ blocks:
\begin{alignat}{2}
\label{xijonGA-1}
[\mathsf{x}_{12}] 
\cdot 
\begin{pmatrix}
I &I
\\
O &I
\end{pmatrix}
&=
\begin{pmatrix}
-I &I
\\
O &I
\end{pmatrix},
&\qquad 
[\mathsf{x}_{03}] 
\cdot 
\begin{pmatrix}
I &O
\\
A &I
\end{pmatrix}
&=
\begin{pmatrix}
-I &O
\\
-A &I
\end{pmatrix},
\\
\label{xijonGA-2}
[\mathsf{x}_{23}] 
\cdot 
\begin{pmatrix}
I &O
\\
I &I
\end{pmatrix}
&=
\begin{pmatrix}
-I &O
\\
-I &I
\end{pmatrix},
&\qquad
[\mathsf{x}_{01}] 
\cdot 
\begin{pmatrix}
I &I
\\
A &O
\end{pmatrix}
&=
\begin{pmatrix}
-I &I
\\
-A &O
\end{pmatrix},
\\
\label{xijonGA-3}
[\mathsf{x}_{31}] 
\cdot 
\begin{pmatrix}
O &I
\\
I &O
\end{pmatrix}
&=
\begin{pmatrix}
O &I
\\
-I &O
\end{pmatrix},
&\qquad
[\mathsf{x}_{02}] 
\cdot 
\begin{pmatrix}
I &I
\\
A &I
\end{pmatrix}
&=
\begin{pmatrix}
-I &I
\\
-A &I
\end{pmatrix}.
\end{alignat}
\end{enumerate}
\end{lem}
\begin{proof}
(i) $\Leftrightarrow$ (iii): By \textbf{(T1)}--\textbf{(T3)}, $\alpha$ is a basis for $U$ associated with $U_1,U_2,U_3$ if and only if the bases for $U_1, U_2, U_3$ are represented relative to $\alpha$ by the columns of 
$$
\begin{pmatrix} I \\ O \end{pmatrix}, 
\qquad 
\begin{pmatrix} I \\ I \end{pmatrix}, 
\qquad 
\begin{pmatrix} O \\ I \end{pmatrix}, 
$$
respectively. By construction, $A_\alpha(U_0)=A$ if and only if $U_0$ has a basis represented relative to $\alpha$ by the columns of 
$$
\begin{pmatrix} I \\ A \end{pmatrix}.
$$
Combining these representations with \textbf{(TET1${}^\prime$)} yields the equivalence with (iii).

(ii) $\Leftrightarrow$ (iii):  The matrices multiplied on the right of  $[\mathsf{x}_{12}]$, $[\mathsf{x}_{23}]$, $[\mathsf{x}_{31}]$, $[\mathsf{x}_{03}]$, $[\mathsf{x}_{01}]$, $[\mathsf{x}_{02}]$ in \eqref{xijonGA-1}--\eqref{xijonGA-3} are all invertible. Right-multiplying both sides by their inverses directly recovers the matrices in \eqref{xijonGA}.
\end{proof}

With the preliminary results in place, we now proceed to the proof of Theorem \ref{thm:4&tet}.

\begin{proof}[Proof of Theorem \ref{thm:4&tet}(i)]
(Existence): Let $\alpha=\{u_i\}_{i=0}^{2n-1}$ be a basis for $\G_A$ with respect to which the actions of $x_{12},x_{23},x_{31},x_{03},x_{01},x_{02}$ on $\G_A$ are represented by the matrices in \eqref{xijonGA}. 
Let $U_1,U_2,U_3$ be the $n$-dimensional subspaces of $\G_A$ satisfying \textbf{(SL0)} associated with $\alpha$.
By Theorem \ref{thm:Phi} there exists a unique $n$-dimensional subspace $U_0$ of $\G_A$ satisfying \eqref{U0i=0} such that $A_\alpha(U_0)=A$. Thus, the quadruple $\{U_i\}_{i\in \I}$ satisfies \textbf{(TET0)}. By Lemma \ref{lem1:4&tet}, there exist linear operators $\mathsf{x}_{ij}$ on $\G_A$ for all distinct $i,j\in \I$ satisfying \textbf{(TET1${}^\prime$)}. According to Lemma \ref{lem2:4&tet}, the actions of $x_{12}$, $x_{23}$, $x_{31}$, $x_{03}$, $x_{01}$, $x_{02}$ on $\G_A$ coincide with $\mathsf{x}_{12}$, $\mathsf{x}_{23}$, $\mathsf{x}_{31}$, $\mathsf{x}_{03}$, $\mathsf{x}_{01}$, $\mathsf{x}_{02}$, respectively. Consequently, the quadruple $\{U_i\}_{i\in \I}$ satisfies \textbf{(TET1)}. This establishes existence.

(Uniqueness): 
Let $\{U_i\}_{i\in \I}$ be any quadruple of $n$-dimensional subspaces of $\G_A$ satisfying \textbf{(TET0)} and \textbf{(TET1)}. 
By \textbf{(TET0)} and since $\dim \G_A=2\dim U_i$ for all $i\in \I$, we have $\G_A=U_i\oplus U_j$ for all distinct $i,j\in \I$. 
Since ${\rm char}\,\F\neq 2$, it follows from \textbf{(TET1)} that for any distinct $i,j\in \I$, $U_i$ is the eigenspace of $x_{ij}$ on $\G_A$ corresponding to eigenvalue $-1$. 
This establishes uniqueness.
\end{proof}

\begin{proof}[Proof of Theorem \ref{thm:4&tet}(ii)] 
(Existence): Let $U$ be a $2n$-dimensional vector space containing four $n$-dimensional subspaces $\{U_i\}_{i\in \I}$ that satisfy \textbf{(TET0)}. By Lemma \ref{lem1:4&tet}, there exist unique linear operators $\mathsf{x}_{ij}$ on $U$ for all distinct $i,j\in \I$ satisfying \textbf{(TET1${}^\prime$)}. Since $U_1,U_2,U_3$ satisfy \textbf{(SL0)}, there exists a basis $\alpha$ for $U$ associated with $U_1,U_2,U_3$. Set $A = A_\alpha(U_0)$, which belongs to $\A_n$ by Theorem \ref{thm:Phi}. It follows from Lemma \ref{lem2:4&tet} that $U$ admits a $\boxtimes$-module structure isomorphic to $\G_A$, under which the generators $x_{12}$, $x_{23}$, $x_{31}$, $x_{03}$, $x_{01}$, $x_{02}$ of $\boxtimes$ act on $U$ as $\mathsf{x}_{12}$, $\mathsf{x}_{23}$, $\mathsf{x}_{31}$, $\mathsf{x}_{03}$, $\mathsf{x}_{01}$, $\mathsf{x}_{02}$, respectively. Consequently, the $\boxtimes$-module $U$ satisfies \textbf{(TET1)}. This establishes existence.

(Uniqueness): 
Let $U$ be a $2n$-dimensional $\boxtimes$-module containing four $n$-dimensional subspaces $\{U_i\}_{i\in \I}$ that satisfy \textbf{(TET0)} and \textbf{(TET1)}. Then the actions of the generators $x_{12}$, $x_{23}$, $x_{31}$, $x_{03}$, $x_{01}$, $x_{02}$ of $\boxtimes$ on $U$ coincide with the unique linear operators $\mathsf{x}_{12}$, $\mathsf{x}_{23}$, $\mathsf{x}_{31}$, $\mathsf{x}_{03}$, $\mathsf{x}_{01}$, $\mathsf{x}_{02}$ on $U$ provided by Lemma \ref{lem1:4&tet}, respectively. This  establishes uniqueness. 
\end{proof}

\begin{lem}
\label{lem:123A_uniqueness}
Let $U$ denote a $2n$-dimensional $\boxtimes$-module. Then the following conditions are equivalent:
\begin{enumerate}
\item  $U$ is isomorphic to $\G_A$ for some $A\in \A_n$.

\item  There exists a quadruple of $n$-dimensional subspaces $\{U_i\}_{i\in \I}$ of $U$ satisfying {\rm \textbf{(TET0)}} and {\rm \textbf{(TET1)}}. 
\end{enumerate}
\end{lem}
\begin{proof}
(i) $\Rightarrow$ (ii): Immediate from Theorem \ref{thm:4&tet}(i).

(ii) $\Rightarrow$ (i): Immediate from Theorem \ref{thm:4&tet}(ii).
\end{proof}

\begin{lem}
\label{lem:123A_criterion}
Let $U$ denote a $2n$-dimensional $\boxtimes$-module containing four $n$-dimensional subspaces $\{U_i\}_{i\in \I}$ that satisfy {\rm \textbf{(TET0)}} and {\rm \textbf{(TET1)}}. 
For any basis $\alpha$ for $U$ and any $A\in \A_n$, the following conditions are equivalent:
\begin{enumerate}
\item $\alpha$ is a basis for $U$ associated with $U_1,U_2,U_3$ and $A_\alpha(U_0)=A$.

\item The matrices representing $x_{12}$, $x_{23}$, $x_{31}$, $x_{03}$, $x_{01}$, $x_{02}$ on $U$ with respect to $\alpha$ are the matrices given in \eqref{xijonGA}.
\end{enumerate}
\end{lem}
\begin{proof}
Immediate from Lemma \ref{lem2:4&tet}.
\end{proof}

\begin{proof}[Proof of Theorem \ref{thm:GA&bf}]
($\Rightarrow$): 
Suppose that $\langle \cdot , \cdot \rangle$ is a $\boxtimes$-invariant bilinear form on $\G_A$. Let $i\in \I$ and pick any $j\in \I$ with $j\neq i$. 
For any $u,v\in U_i$, condition \textbf{(TET1)} implies that $x_{ij} u=-u$ and $x_{ij}  v =-v$, and hence
\begin{gather*}
-2\langle u, v\rangle=\langle x_{ij} u, v\rangle + \langle u, x_{ij}v\rangle=0.
\end{gather*}
Since $\mathrm{char}\,\F \neq 2$, this yields $\langle u, v\rangle = 0$ for all $u,v\in U_i$. Since $i\in \I$ was chosen arbitrarily, we obtain $\langle U_i, U_i \rangle=\{0\}$ for all $i\in \I$.

($\Leftarrow$): 
Suppose that $\langle U_i, U_i \rangle=\{0\}$ for all $i\in \I$. 
Let $i,j\in \I$ with $i\neq j$.
Let $u,v\in \G_A$ be given. 
Since $U_i\oplus U_j=\G_A$, there exist unique $u_i,v_i\in U_i$ and $u_j,v_j\in U_j$ such that $u=u_i+u_j$ and $v=v_i+v_j$. Condition \textbf{(TET1)} implies that $x_{ij} u_i=-u_i$, $x_{ij} v_i = -v_i$, $x_{ij}u_j=u_j$, and $x_{ij}v_j=v_j$. Then 
\begin{align*}
\langle x_{ij}u, v\rangle + \langle u, x_{ij}v\rangle
&=\langle u_j-u_i, v_i+v_j\rangle
+\langle u_i+u_j, v_j-v_i\rangle 
\\
&=2 \langle u_j, v_j\rangle-2\langle u_i, v_i\rangle
\qquad \text{(by bilinearity)}
\\
&=0 \qquad \text{(since $\langle U_i, U_i\rangle=\{0\}$ and $\langle U_j, U_j\rangle=\{0\}$)}.
\end{align*}
This shows that $\langle x_{ij}u, v\rangle + \langle u, x_{ij}v\rangle=0$ for all $u,v\in \G_A$. Since $\boxtimes$ is generated by $x_{ij}$ for all distinct $i,j\in \I$, it follows that $\langle \cdot, \cdot \rangle$ is $\boxtimes$-invariant.
\end{proof}

Let $V$ be a vector space with finite positive dimension $m$. 
Let $\{v_i\}_{i=0}^{m-1}$ be a basis for $V$. Let $\langle \cdot,\cdot \rangle$ be a bilinear form on $V$. Recall that the {\it Gram matrix} of $\langle \cdot,\cdot \rangle$ with respect to $\{v_i\}_{i=0}^{m-1}$ is a matrix in $\Mat_m$ whose $(i,j)$-entry is given by  
$\langle v_i, v_j \rangle$ for all $i,j\in\{0,1,\ldots,m-1\}$.

To facilitate the proof of Theorem \ref{thm:GAiso}, we present the following characterization of similarity in $\A_n$.

\begin{lem}
\label{lem:similarity} 
Let $U$ be a $2n$-dimensional vector space containing three $n$-dimensional subspaces $U_1,U_2,U_3$ that satisfy {\rm\textbf{(SL0)}}. Let $\U_n$ denote the set of all $n$-dimensional subspaces $U_0$ of $U$ satisfying {\rm\eqref{U0i=0}}.
For $A,B\in \A_n$, the following conditions are equivalent:
\begin{enumerate}
\item $A$ is similar to $B$.

\item For any basis $\alpha$ for $U$ associated with $U_1,U_2,U_3$, there exist a unique element $U_0\in \U_n$ and a basis $\beta$ for $U$ associated with $U_1,U_2,U_3$ such that 
$A_\alpha(U_0)=A$ and $A_\beta(U_0)=B$.

\item For any basis $\beta$ for $U$ associated with $U_1,U_2,U_3$, there exist a unique element $U_0\in \U_n$ and a basis $\alpha$ for $U$ associated with $U_1,U_2,U_3$ such that 
$A_\alpha(U_0)=A$ and $A_\beta(U_0)=B$.

\item There exist an element $U_0\in \U_n$ and two bases $\alpha$ and $\beta$ for $U$ associated with $U_1,U_2,U_3$ such that 
$A_\alpha(U_0)=A$ and $A_\beta(U_0)=B$. 
\end{enumerate}
\end{lem}
\begin{proof}
(i) $\Rightarrow$ (ii): By (i) there exists a $P\in \GL_n$ such that $B=P^{-1} A P$. Let $\alpha$ be a basis for $U$ associated with $U_1,U_2,U_3$. By Theorem \ref{thm:Phi}, there exists a unique $n$-dimensional subspace $U_0$ of $U$ satisfying \eqref{U0i=0} such that $A_\alpha(U_0)=A$.
By Lemma \ref{lem:P}, the invertible matrix $P$ determines  a basis $\beta$ for $U$ associated with $U_1,U_2,U_3$ such that $P=P_\alpha^\beta$. Combined with Proposition \ref{prop:Phialpha<->beta}, this implies that 
$$
A_\beta(U_0)=P^{-1} A_\alpha(U_0) P.
$$ 
Since $A_\alpha(U_0)=A$, this yields $A_\beta(U_0)=B$, which proves statement (ii).

(i) $\Rightarrow$ (iii): This is similar to the proof of (i) $\Rightarrow$	 (ii).

(ii) $\Rightarrow$ (iv) and (iii) $\Rightarrow$ (iv): These implications are immediate.

(iv) $\Rightarrow$ (i):  
Applying Proposition \ref{prop:Phialpha<->beta} to (iv), it follows that 
\begin{gather*}
B=A_\beta(U_0)=(P_\alpha^\beta)^{-1} A_\alpha(U_0) P_\alpha^\beta=(P_\alpha^\beta)^{-1} A P_\alpha^\beta,
\end{gather*}
which proves statement (i).
\end{proof}

\begin{proof}[Proof of Theorem \ref{thm:GAiso}] 
Let $A, B \in \A_n$. By Theorem \ref{thm:4&tet}(i), there exists a unique quadruple of $n$-dimensional subspaces $\{U_i\}_{i\in \I}$ of $\G_A$ satisfying {\rm \textbf{(TET0)}} and {\rm \textbf{(TET1)}}. 
By Lemma \ref{lem:123A_criterion}, there exists a basis $\alpha$ for $\G_A$ associated with $U_1,U_2,U_3$ such that $A_\alpha(U_0)=A$.

($\Rightarrow$): 
Suppose that the $\boxtimes$-module $\G_A$ is isomorphic to $\G_B$. 
Then there exists a basis $\beta$ for $\G_A$ with respect to which the actions of $x_{12}, x_{23}, x_{31}, x_{03}, x_{01}, x_{02}$ on $\G_A$ are represented by the matrices in \eqref{xijonGA} with $A$ replaced by $B$. 
By Lemma \ref{lem:123A_criterion}, $\beta$ is a basis for $\G_A$ associated with $U_1,U_2,U_3$ and $A_\beta(U_0)=B$. 
This satisfies condition (iv) of Lemma \ref{lem:similarity}. Therefore $A$ is similar to $B$.

($\Leftarrow$): Suppose that $A$ is similar to $B$. Applying Lemma \ref{lem:similarity}(ii) to $\alpha$ yields a basis $\beta$ for $\G_A$ associated with $U_1,U_2,U_3$ such that $A_\beta(U_0)=B$. By Lemma \ref{lem:123A_criterion}, the $\boxtimes$-module $\G_A$ is isomorphic to $\G_B$. 
\end{proof}

\subsection{$\boxtimes$-submodules and quotient $\boxtimes$-modules of $\G_A$}
\label{subsec:submod_GA}

Recall the construction of the $\boxtimes$-module $\G_A$ for any $A\in \A_n$.
Combined with Theorem \ref{thm:GAiso},
it is easy to see that if $A$ is similar to 
\begin{gather}
\label{upperblock}
\begin{pmatrix}
B &D
\\
O &C
\end{pmatrix}
\end{gather}
for some $B\in \A_m,C\in \A_{n-m}$ and $D\in \Mat_{m\times (n-m)}$ with $1\leq m\leq n-1$, then $\G_A$ contains a nonzero proper  $\boxtimes$-submodule isomorphic to $\G_B$.

Conversely, in this section we shall establish that every nonzero proper $\boxtimes$-submodule of $\G_A$ is isomorphic to $\G_B$ for some $B \in \A_m$ with $1 \leq m \leq n-1$. Furthermore, we show that in this case $A$ must be similar to a block upper-triangular matrix of the form 
\eqref{upperblock}
for some $C \in \A_{n-m}$ and $D \in \Mat_{m \times (n-m)}$.

\begin{lem}
[\!\!{\cite[Corollary 12.1]{tet05}}]
\label{lem:sl2->tet}
For any three mutually distinct $i,j,k\in \I$, there exists a Lie algebra homomorphism $\sl_2\to \boxtimes$ that sends 
\begin{eqnarray*}
(x,y,z) &\mapsto & (x_{ij},x_{jk},x_{ki}). 
\end{eqnarray*}
\end{lem}
\begin{proof}
Immediate from \eqref{equitablebasis} and Definition \ref{defn:tetAlgebra}(ii). 
\end{proof}

Via pullback along the Lie algebra homomorphism $\sl_2\to \boxtimes$ in Lemma \ref{lem:sl2->tet}, any $\boxtimes$-module $U$ inherits an $\mathfrak{sl}_2$-module structure, which we denote by $U^{(ijk)}$.

\begin{lem}
\label{lem:GAijk=Gn}
For any $A\in \A_n$ and any three mutually distinct $i,j,k\in \I$, the $\sl_2$-module $\G_A^{(ijk)}$ is isomorphic to $G_n$.
\end{lem}
\begin{proof}
By Theorem \ref{thm:4&tet}(i), there exists a unique quadruple of $n$-dimensional subspaces $U_0, U_1, U_2, U_3$ of $\G_A$ satisfying \textbf{(TET0)} and \textbf{(TET1)}. 
Then the $n$-dimensional subspaces $U_i, U_j, U_k$ of $\G_A^{(ijk)}$ satisfy conditions \textbf{(SL0)}--\textbf{(SL3)}. By Lemma \ref{lem:123_uniqueness}, the $\sl_2$-module $\G_A^{(ijk)}$ is isomorphic to $G_n$. 
\end{proof}

\begin{prop}
\label{prop:submodule_GA}
Let $A\in \A_n$ and let $\{U_i\}_{i\in \I}$ denote the unique quadruple of $n$-dimensional subspaces of $\G_A$ satisfying {\rm \textbf{(TET0)}} and {\rm \textbf{(TET1)}.} 
For any nonzero proper subspace $V$ of $\G_A$, the following conditions are equivalent:
\begin{enumerate}
\item $V$ is a $\boxtimes$-submodule of $\G_A$.

\item $\dim V=2 \dim U_i\cap V$ for all $i\in \I$.

\item $\dim \G_A/V=2\dim (U_i+V)/V$ for all $i\in \I$.
\end{enumerate}
Furthermore, if the equivalent conditions {\rm (i)--(iii)} hold, 
then there exists an integer $m$ with $1\leq m\leq n-1$ such that the following statements are true:
\begin{enumerate}
\item[{\rm (a)}] $V$ is isomorphic to $\G_B$ for some $B\in \A_m$.

\item[{\rm (b)}] $\{U_i\cap V\}_{i\in \I}$ is the quadruple of $m$-dimensional subspaces of $V$ satisfying {\rm \textbf{(TET0)}} and {\rm \textbf{(TET1)}}.

\item[{\rm (c)}] $\G_A/V$ is isomorphic to $\G_C$ for some $C\in \A_{n-m}$.

\item[{\rm (d)}] $\{(U_i+V)/V\}_{i\in \I}$ is the quadruple of $(n-m)$-dimensional subspaces of $\G_A/V$ satisfying {\rm \textbf{(TET0)}} and {\rm \textbf{(TET1)}}.
\end{enumerate}
\end{prop}
\begin{proof}
The Lie algebra $\boxtimes$ is generated by the images of the Lie algebra homomorphisms in Lemma \ref{lem:sl2->tet} indexed by all distinct triples $(i,j,k)$ in $\I$. 
Consequently, $V$ is a $\boxtimes$-submodule of $\G_A$ if and only if $V$ is an $\sl_2$-submodule of $\G_A^{(ijk)}$ for any three mutually distinct $i,j,k\in \I$. 
By Lemma \ref{lem:GAijk=Gn}, the $\sl_2$-module $\G_A^{(ijk)}$ is isomorphic to $G_n$ for any three mutually distinct $i,j,k\in \I$. 
The equivalence of (i)--(iii) now follows directly from Proposition \ref{prop:submodule_Gn}(i)--(iii).

Suppose that conditions (i)--(iii) hold. Applying Proposition \ref{prop:submodule_Gn}(b) and (d) to all distinct triples $(i,j,k)$ in $\I$ yields an integer $m$ with $1\leq m\leq n-1$ such that statements (b) and (d) hold. Statements (a) and (c) then follow from Lemma \ref{lem:123A_uniqueness}.
\end{proof}

\begin{lem}
\label{lem:U=V+W(tet)} 
Let $m$ be an integer with $1\leq m\leq n-1$. Let 
$A\in \A_n$, $B\in \A_m$ and $C\in \A_{n-m}$. 
Let $\{U_i\}_{i\in \I}$ denote the unique quadruple of $n$-dimensional subspaces of $\G_A$ satisfying {\rm \textbf{(TET0)}} and {\rm \textbf{(TET1)}.}
Suppose that the $\boxtimes$-module $\G_A$ is isomorphic to 
$$
\G_B\oplus \G_C.
$$
Then there exists a basis $\alpha$ for $\G_A$ associated with $U_1,U_2,U_3$ such that 
\begin{gather}
\label{V+W:U0<->A}
A_\alpha(U_0)=
B\oplus C.
\end{gather}
In particular, the matrix $A$ is similar to \eqref{V+W:U0<->A}.
\end{lem}
\begin{proof}
Since $\G_A$ is isomorphic to $\G_B\oplus \G_C$, there exist a $2m$-dimensional $\boxtimes$-submodule $V$ of $\G_A$ isomorphic to $\G_B$ and a $2(n-m)$-dimensional $\boxtimes$-submodule $W$ of $\G_A$ isomorphic to $\G_C$ such that 
$\G_A=V\oplus W$.

By Proposition \ref{prop:submodule_GA}(b), the quadruple $\{U_i\cap V\}_{i\in \I}$ consists of $m$-dimensional subspaces of $V$ satisfying \textbf{(TET0)} and \textbf{(TET1)}. 
Since $V$ is isomorphic to $\G_B$, Lemma \ref{lem:123A_criterion} yields a basis $\beta=\{v_i\}_{i=0}^{2m-1}$ for $V$ associated with $U_1\cap V$, $U_2\cap V$, $U_3\cap V$ such that $A_\beta(U_0\cap V)=B$. Hence 
\begin{gather}
\label{V0<->B}
v_i+\sum_{j=0}^{m-1} B_{ji} v_{m+j}\in U_0\cap V
\qquad 
(0\leq i\leq m-1).
\end{gather}
Similarly, there exists a basis $\gamma=\{w_i\}_{i=0}^{2(n-m)-1}$ for $W$ associated with $U_1\cap W$, $U_2\cap W$, $U_3\cap W$ such that $A_\gamma(U_0\cap W)=C$.
Hence 
\begin{gather}
\label{W0<->C}
w_i+\sum_{j=0}^{n-m-1} C_{ji} w_{n-m+j}\in U_0\cap W
\qquad 
(0\leq i\leq n-m-1).
\end{gather}

By Lemma \ref{lem:submodule&123basis_Gn}(i), the sequence 
\eqref{V+W=123basis}, denoted here by $\alpha$, is a basis for $\G_A$ associated with $U_1,U_2,U_3$. 
By the definition of $A_\alpha(U_0)$, the relations \eqref{V0<->B} and \eqref{W0<->C} imply the equality \eqref{V+W:U0<->A}.  
Since $\G_A$ is isomorphic to $\G_{A_\alpha(U_0)}$ by Lemma \ref{lem:123A_criterion}, it follows from Theorem \ref{thm:GAiso} that $A$ is similar to \eqref{V+W:U0<->A}. 
\end{proof}

\begin{lem}
\label{lem2:U=V&U/V(tet)}
Let $m$ be an integer with $1\leq m\leq n-1$. Let $A\in \A_n$, $B\in \A_m$ and $C\in \A_{n-m}$.  
Let $\{U_i\}_{i\in \I}$ denote the unique quadruple of $n$-dimensional subspaces of $\G_A$ satisfying {\rm \textbf{(TET0)}} and {\rm \textbf{(TET1)}.} 
Suppose that $V$ is a $\boxtimes$-submodule of $\G_A$  isomorphic to $\G_B$ and that $\G_A/V$ is isomorphic to $\G_C$.
Then there exists a basis $\alpha$ for $\G_A$ associated with $U_1,U_2,U_3$ such that 
\begin{gather}
\label{V+U/V:U0<->A}
A_\alpha(U_0)=
\begin{pmatrix}
B &D
\\
O &P^{-1} C P
\end{pmatrix}
\end{gather}
for some $D\in \Mat_{m\times (n-m)}$ and some $P\in \GL_{n-m}$. Moreover, the matrix $A$ is similar to \eqref{V+U/V:U0<->A}.
\end{lem}
\begin{proof}
By Proposition \ref{prop:submodule_GA}(b), the quadruple $\{U_i\cap V\}_{i\in \I}$ consists of $m$-dimensional subspaces of $V$ satisfying conditions \textbf{(TET0)} and \textbf{(TET1)}. Since $V$ is isomorphic to $\G_B$, Lemma \ref{lem:123A_criterion} yields a basis $\beta=\{v_i\}_{i=0}^{2m-1}$ for $V$ associated with $U_1\cap V$, $U_2\cap V$, $U_3\cap V$ such that $A_\beta(U_0\cap V)=B$.

By Lemma \ref{lem:GAijk=Gn}, the $\sl_2$-module $\G_A^{(123)}$ is isomorphic to $G_n$. Observe that $V$ is an $\sl_2$-submodule of $\G_A^{(123)}$. By Proposition \ref{prop:submodule_Gn}(a), the $\sl_2$-module $V$ is isomorphic to $G_m$. Since the $\sl_2$-module $G_n$ is completely reducible, there exists an $\sl_2$-submodule $W$ of $\G_A^{(123)}$ such that $\G_A^{(123)}=V\oplus W$. Then $W$ is isomorphic to $G_{n-m}$. It follows from Proposition \ref{prop:submodule_Gn}(b) that $U_1\cap W$, $U_2\cap W$, $U_3\cap W$ are three $(n-m)$-dimensional subspaces of $W$ satisfying condition \textbf{(SL0)}. Thus, $W$ admits a basis $\{w_i\}_{i=0}^{2(n-m)-1}$ associated with $U_1\cap W$, $U_2\cap W$, $U_3\cap W$.

By Lemma \ref{lem:submodule&123basis_Gn}(iii), $\gamma=\{w_i+V\}_{i=0}^{2(n-m)-1}$ is a basis for $\G_A/V$ associated with $(U_1+V)/V, (U_2+V)/V, (U_3+V)/V$. By Proposition \ref{prop:submodule_GA}(d), the quadruple $\{(U_i+V)/V\}_{i\in \I}$ consists of $(n-m)$-dimensional subspaces of $\G_A/V$ satisfying conditions \textbf{(TET0)} and \textbf{(TET1)}. By Lemma \ref{lem:123A_criterion}, the quotient $\boxtimes$-module $\G_A/V$ is isomorphic to $\G_{A_\gamma((U_0+V)/V)}$. Since $\G_A/V$ is also isomorphic to $\G_C$ by assumption, Theorem \ref{thm:GAiso} ensures that $A_\gamma((U_0+V)/V)$ is similar to $C$, so there exists a matrix $P\in \GL_{n-m}$ such that 
$$
A_\gamma((U_0+V)/V)=P^{-1}C P. 
$$

By Lemma \ref{lem:submodule&123basis_Gn}(i), the sequence
\eqref{V+W=123basis}, denoted here by $\alpha$, is a basis for $\G_A$ associated with $U_1,U_2,U_3$. 
Recall that the entries of $A_\alpha(U_0)$ are the unique scalars satisfying the following relations:
\begin{align}
&v_i+\sum_{j=0}^{m-1} A_\alpha(U_0)_{ji} v_{m+j}+\sum_{j=m}^{n-1} A_\alpha(U_0)_{ji} w_{n-2m+j}\in U_0
\qquad (0\leq i\leq m-1);
\label{B}
\\
&w_i+\sum_{j=0}^{m-1} A_\alpha(U_0)_{j,m+i} v_{m+j}+\sum_{j=m}^{n-1} A_\alpha(U_0)_{j,m+i} w_{n-2m+j}\in U_0
\qquad (0\leq i\leq n-m-1).
\label{P-1CP}
\end{align}
On the other hand, the entries of $A_\beta(U_0\cap V)$ satisfy the following relation:
$$
v_i+\sum_{j=0}^{m-1} A_\beta(U_0\cap V)_{ji} v_{m+j}\in U_0\cap V
\qquad (0\leq i\leq m-1).
$$
Since $U_0\cap V\subseteq U_0$, comparing the above relation with \eqref{B} yields
\begin{align}
A_\alpha(U_0)_{ji}&=A_\beta(U_0\cap V)_{ji} \qquad 
(0\leq i,j\leq m-1); 
\label{AL-1}
\\
A_\alpha(U_0)_{ji}&=0 \qquad 
\text{($0\leq i\leq m-1$ and $m\leq j\leq n-1$)}.
\label{AL-2}
\end{align}
The relation \eqref{P-1CP} implies 
$$
w_i+\sum_{j=m}^{n-1} A_\alpha(U_0)_{j,m+i} w_{n-2m+j}+V
\in 
(U_0+V)/V
\qquad (0\leq i\leq n-m-1).
$$
Hence 
\begin{align}
\label{AR-2}
A_\gamma((U_0+V)/V)_{ji}= A_\alpha(U_0)_{m+j,m+i}
\qquad 
(0\leq i,j\leq n-m-1).
\end{align}
By \eqref{AL-1}--\eqref{AR-2} the matrix $A_\alpha(U_0)$ is of the form 
$$
\begin{pmatrix}
A_\beta(U_0\cap V) &D
\\
O &A_\gamma((U_0+V)/V)
\end{pmatrix}
$$
for some $D\in \Mat_{m\times(n-m)}$.
Since $A_\beta(U_0\cap V)=B$ and $A_\gamma((U_0+V)/V)=P^{-1}C P$, this establishes \eqref{V+U/V:U0<->A}. 
Since $\G_A$ is isomorphic to $\G_{A_\alpha(U_0)}$, it follows from Theorem \ref{thm:GAiso} that $A$ is similar to \eqref{V+U/V:U0<->A}. 
\end{proof}

\subsection{Proofs of Theorems \ref{thm:GAirr} and \ref{thm:GAcs}}\label{subsec:proofs_tet2}

\begin{proof}[Proof of Theorem \ref{thm:GAirr}]
By elementary linear algebra, the characteristic polynomial of $A$ is reducible if and only if the matrix $A$ is similar to a block upper-triangular matrix of the form \eqref{upperblock} for some $B \in \A_m$, $C \in \A_{n-m}$, and $D \in \Mat_{m \times (n-m)}$ with $1 \leq m \leq n-1$. As noted at the beginning of Subsection \ref{subsec:submod_GA}, the latter condition implies that the $\boxtimes$-module $\G_A$ contains a nonzero proper $\boxtimes$-submodule isomorphic to $\G_B$, so $\G_A$ is reducible. This proves the ``only if'' part. 

Conversely, suppose that the $\boxtimes$-module $\G_A$ is reducible. Then there exists a nonzero proper $\boxtimes$-submodule $V$ of $\G_A$. By Proposition \ref{prop:submodule_GA}(a) and (c), $V$ is isomorphic to $\G_B$ for some $B \in \A_m$ 
and $\G_A/V$ is isomorphic to $\G_C$ for some $C\in \A_{n-m}$, where $m$ is an integer with $1\leq m\leq n-1$. 
By Lemma \ref{lem2:U=V&U/V(tet)}, the matrix $A$ is similar to a block upper-triangular matrix of the form \eqref{upperblock} with $C$ replaced by $P^{-1}CP \in \A_{n-m}$ for some $P \in \GL_{n-m}$. This proves the ``if'' part.
\end{proof}

Recall from Section \ref{sec:intro} that, for any monic polynomial $p$ over $\F$ with $\deg p\geq 1$, the notation $A_p$ denotes the companion matrix of $p$.

\begin{proof}[Proof of Theorem \ref{thm:GAcs}]
(i) and (ii): By elementary linear algebra, the characteristic polynomial of $A$ has the factorization \eqref{dec_f(A)} if and only if $A$ is similar to a block upper-triangular matrix $B$ of the form 
\begin{gather*}
\left(
\begin{array}{ccccccccccc}
A_{p_1} & & & & & & & & & &* \\
& \ddots & & & & & & & & & \\
& & A_{p_1} & & & & & & & & \\
& & & A_{p_2} & & & & & & & \\
& & & & \ddots & & & & & & \\
& & & & & A_{p_2} & & & & & \\
& & & & & & \ddots & & & & \\
& & & & & & & \ddots & & & \\
& & & & & & & & A_{p_k} & & \\
& & & & & & & & & \ddots & \\
O & & & & & & & & & & A_{p_k}
\end{array}
\right)
\begin{array}{l}
\left.\begin{array}{c} \vphantom{A_{p_1}} \\ \vphantom{\ddots} \\ \vphantom{A_{p_1}} \end{array}\right\} m_1 \text{ times} \\
\left.\begin{array}{c} \vphantom{A_{p_2}} \\ \vphantom{\ddots} \\ \vphantom{A_{p_2}} \end{array}\right\} m_2 \text{ times} \\
\\
\vphantom{\ddots} 
\\
\left.\begin{array}{c} \vphantom{A_{p_k}} \\ \vphantom{\ddots} \\ \vphantom{A_{p_k}} \end{array}\right\} m_k \text{ times}
\end{array}.
\end{gather*}
By Theorem \ref{thm:GAiso}, the $\boxtimes$-module $\G_A$ is isomorphic to $\G_{B}$.

The block upper-triangular structure of $B$ yields a filtration of $\boxtimes$-submodules for $\G_{B}$ whose successive quotients are isomorphic to 
$$
\underbrace{\G_{A_{p_1}}, \ldots, \G_{A_{p_1}}}_{m_1 \text{ times}}, \, \underbrace{\G_{A_{p_2}}, \ldots, \G_{A_{p_2}}}_{m_2 \text{ times}}, \, \ldots, \, \underbrace{\G_{A_{p_k}}, \ldots, \G_{A_{p_k}}}_{m_k \text{ times}}.
$$
By Theorem \ref{thm:GAirr}, the $\boxtimes$-module $\G_{A_{p_i}}$ is irreducible for each $i\in\{1,2,\ldots,k\}$.
Thus, this filtration is a composition series of $\G_{B}$. By the Jordan--H\"{o}lder theorem, statements (i) and (ii) follow.

(iii):  By elementary linear algebra, the minimal polynomial of $A$ is equal to $p_1(t) p_2(t)\cdots p_k(t)$ if and only if $A$ is similar to the block diagonal matrix
\begin{gather*}
B=\underbrace{A_{p_1}\oplus \cdots \oplus A_{p_1}}_{m_1 \text{ times}}\oplus 
\underbrace{A_{p_2}\oplus \cdots \oplus A_{p_2}}_{m_2 \text{ times}}
\oplus  \cdots \oplus  
\underbrace{A_{p_k}\oplus \cdots \oplus A_{p_k}}_{m_k \text{ times}}.
\end{gather*}

Suppose that the minimal polynomial of $A$ is equal to $p_1(t) p_2(t)\cdots p_k(t)$. By Theorem \ref{thm:GAiso}, the $\boxtimes$-module $\G_A$ is isomorphic to $\G_B$,  
which is isomorphic to 
\begin{gather}
\label{GAcs}
\underbrace{\G_{A_{p_1}}\oplus \cdots \oplus \G_{A_{p_1}}}_{m_1 \text{ times}}\oplus 
\underbrace{\G_{A_{p_2}}\oplus \cdots \oplus \G_{A_{p_2}}}_{m_2 \text{ times}}
\oplus  \cdots \oplus  
\underbrace{\G_{A_{p_k}}\oplus \cdots \oplus \G_{A_{p_k}}}_{m_k \text{ times}}.
\end{gather}
By Theorem \ref{thm:GAirr}, the $\boxtimes$-module $\G_{A_{p_i}}$ is irreducible for each $i\in\{1,2,\ldots,k\}$. Consequently, $\G_A$ is completely reducible. 

Conversely, assume that the $\boxtimes$-module $\G_A$ is completely reducible. Together with statements (i) and (ii), this implies that $\G_A$ is isomorphic to \eqref{GAcs}. By Lemma \ref{lem:U=V+W(tet)}, the matrix $A$ is similar to $B$. Consequently, the minimal polynomial of $A$ is equal to $p_1(t) p_2(t)\cdots p_k(t)$. Statement (iii) follows.
\end{proof}

\begin{cor}
Assume that $\F$ is algebraically closed. For any $A\in \A_n$, the $\boxtimes$-module $\G_A$ is completely reducible if and only if $A$ is diagonalizable. 
\end{cor}
\begin{proof}
This follows immediately from Theorem \ref{thm:GAcs}(iii).
\end{proof}

\subsection{Proof of Theorem \ref{thm:GAirr&bf}}\label{subsec:proofs_tet3} 

\begin{lem}
\label{lem1:GAirr&bf}
Let $A\in \A_n$ and let $\{U_i\}_{i\in \I}$ denote the unique quadruple of $n$-dimensional subspaces of $\G_A$ satisfying {\rm {\bf (TET0)}} and {\rm {\bf (TET1)}}. Let $\alpha$ denote a basis for $\G_A$ associated with $U_1,U_2,U_3$ such that $A_\alpha(U_0)=A$. 
For any bilinear form $\langle \cdot,\cdot \rangle$ on $\G_A$, $\langle \cdot,\cdot \rangle$ is $\boxtimes$-invariant if and only if 
there exists a matrix $B\in \Mat_n$ such that $BA=A^TB$ and the Gram matrix of $\langle \cdot,\cdot \rangle$ with respect to $\alpha$ is the $2\times 2$ block matrix with $n\times n$ blocks
$$
\begin{pmatrix}
O & B \\
-B & O
\end{pmatrix}.
$$
\end{lem}
\begin{proof}
Let $M$ be the Gram matrix of $\langle \cdot,\cdot \rangle$ with respect to $\alpha$. 
Since $\alpha$ is a basis for $\G_A$ associated with $U_1,U_2,U_3$ and $A_\alpha(U_0)=A$, the subspaces $U_0,U_1,U_2,U_3$ admit bases represented relative to $\alpha$ by the columns of
$$
\begin{pmatrix} I \\ A \end{pmatrix},
\qquad 
\begin{pmatrix} I \\ O \end{pmatrix},
\qquad 
\begin{pmatrix} I \\ I \end{pmatrix},
\qquad 
\begin{pmatrix} O \\ I \end{pmatrix},
$$
respectively. By Theorem \ref{thm:GA&bf}, the $\boxtimes$-invariance of $\langle \cdot,\cdot \rangle$ is equivalent to the system
\begin{alignat*}{2}
\begin{pmatrix} I & A^T \end{pmatrix} M \begin{pmatrix} I \\ A \end{pmatrix} &= O,
\qquad 
\begin{pmatrix} I & O \end{pmatrix} M \begin{pmatrix} I \\ O \end{pmatrix} &= O,
\\
\begin{pmatrix} I & I \end{pmatrix} M \begin{pmatrix} I \\ I \end{pmatrix} &= O,
\qquad 
\begin{pmatrix} O & I \end{pmatrix} M \begin{pmatrix} O \\ I \end{pmatrix} &= O,
\end{alignat*}
which is readily verified to be equivalent to the required  condition.
\end{proof}

\begin{lem}
\label{lem2:GAirr&bf}
For any $A\in \A_n$, the following statements hold:
\begin{enumerate}
\item There exists a nonzero $\boxtimes$-invariant bilinear form on $\G_A$ if and only if there exists a nonzero matrix $C\in \Mat_n$ commuting with $A$.

\item There exists a nondegenerate $\boxtimes$-invariant bilinear form on $\G_A$ if and only if there exists an invertible matrix $C\in \GL_n$ commuting with $A$.
\end{enumerate}
\end{lem}
\begin{proof}
By elementary linear algebra, the matrix $A^T$ is similar to $A$, so there exists a matrix $P\in \GL_n$ such that $A=P^{-1} A^T P$. If $B\in \Mat_n$ is nonzero (resp. invertible) satisfying $BA=A^TB$, then $C=P^{-1}B$ is also nonzero (resp. invertible) and satisfies $CA=AC$. Conversely, if $C$ is nonzero (resp. invertible) satisfying $CA=AC$, then $B=PC$ is also nonzero (resp. invertible) and satisfies $BA=A^TB$. 

By Lemma \ref{lem1:GAirr&bf}, statements (i) and (ii) immediately follow from the above comments.
\end{proof}

\begin{proof}[Proof of Theorem \ref{thm:GAirr&bf}]
($\Rightarrow$): This is immediate from the remark preceding Theorem \ref{thm:GAirr&bf}.

($\Leftarrow$): Let $p(t)$ be the minimal polynomial of $A$. We first show that $p(t)$ is irreducible. Suppose to the contrary that $p(t)=p_1(t) p_2(t)$ for some polynomials $p_1,p_2$ of positive degrees. 
Set $C=p_1(A)$. Since $p_1(t)$ is a proper factor of $p(t)$, the matrix $C$ is nonzero. By Lemma \ref{lem2:GAirr&bf}(i), there exists a nonzero $\boxtimes$-invariant bilinear form on $\G_A$, which is nondegenerate by hypothesis. By Lemma \ref{lem2:GAirr&bf}(ii), $C$ is invertible. Then 
$$
p_2(A)=C^{-1} p(A)=O,
$$
contradicting the minimality of $p(t)$. Thus $p(t)$ is irreducible.
Consequently, the characteristic polynomial of $A$ is equal to $p(t)^m$,  where $m=\frac{n}{\deg p}$. 

By Theorem \ref{thm:GAcs}(iii), the $\boxtimes$-module $\G_A$ is completely reducible. By Theorem \ref{thm:GAcs}(i) and (ii), $\G_A$ is isomorphic to
$$
\underbrace{\G_{A_p}\oplus \cdots \oplus \G_{A_p}}_{m \text{ times}},
$$
where $m=\frac{n}{\deg p}$.
By Lemma \ref{lem:U=V+W(tet)}, $A$ is similar to
$$
B=\underbrace{A_p\oplus \cdots \oplus A_p}_{m \text{ times}},
$$
so $B=P^{-1} A P$ for some $P\in \GL_n$. Consider the block diagonal matrix with $m$ diagonal blocks of size $\deg p \times \deg p$ given by
$$
C=I \oplus \underbrace{O\oplus \cdots \oplus O}_{m-1 \text{ times}}.
$$
By construction, $C$ commutes with $B$, so $PCP^{-1}$ commutes with $A$. Since $PCP^{-1}$ is nonzero and by Lemma \ref{lem2:GAirr&bf}(i), there exists a nonzero $\boxtimes$-invariant bilinear form on $\G_A$, which is nondegenerate by hypothesis. By Lemma \ref{lem2:GAirr&bf}(ii), $C$ is invertible, whence $m=1$. Therefore the characteristic polynomial of $A$ is irreducible and Theorem \ref{thm:GAirr} yields that $\G_A$ is irreducible.
\end{proof}

\subsection{The $\sigma(1) \sigma(2) \sigma(3)$-bases for $\G_A$ for all $\sigma\in \S_{\I}$}
\label{subsec:sigma_bases}

Fix a matrix $A\in \A_n$ and let $\{U_i\}_{i\in\I}$ denote the quadruple of $n$-dimensional subspaces of $\G_A$ satisfying \textbf{(TET0)} and \textbf{(TET1)}. 
Let $\S_{\I}$ denote the permutation group on $\I$. Let $\sigma \in \S_{\I}$ be given. 
The $n$-dimensional subspaces $U_{\sigma(1)},U_{\sigma(2)},U_{\sigma(3)}$ satisfy \textbf{(SL0)}. 
For brevity, a basis for $\G_A$ associated with $U_{\sigma(1)},U_{\sigma(2)},U_{\sigma(3)}$ is referred to as a {\it $\sigma(1) \sigma(2) \sigma(3)$-basis for $\G_A$}. For any $\sigma(1) \sigma(2) \sigma(3)$-basis $\alpha=\{u_i\}_{i=0}^{2n-1}$ for $\G_A$, it follows from Theorem \ref{thm:Phi} that there exists a unique matrix $A_\alpha(U_{\sigma(0)})\in \A_n$ such that 
$$
u_i+\sum_{j=0}^{n-1} A_\alpha(U_{\sigma(0)})_{ji}u_{n+j}\in U_{\sigma(0)}
\qquad 
\text{for all $i\in \{0,1,\ldots,n-1\}$}.
$$
By Lemma \ref{lem:P}  the transition matrix from a $\sigma(1) \sigma(2) \sigma(3)$-basis $\alpha=\{u_i\}_{i=0}^{2n-1}$ for $\G_A$ to another $\sigma(1) \sigma(2) \sigma(3)$-basis $\beta=\{v_i\}_{i=0}^{2n-1}$ for $\G_A$ is of the form 
$$
\begin{pmatrix}
P_\alpha^\beta &O
\\
O & P_\alpha^\beta
\end{pmatrix},
$$ 
where $P_\alpha^\beta\in \GL_n$ is given by the formulae \eqref{id:wi} or \eqref{id:wn+i}.
By Proposition \ref{prop:Phialpha<->beta},  $A_\beta(U_{\sigma(0)})=(P_\alpha^\beta)^{-1} A_\alpha(U_{\sigma(0)}) P_\alpha^\beta$.

Now, we fix a $123$-basis $\alpha$ for $\G_A$ such that $A_\alpha(U_0)=A$. In light of the above discussion, for each $\sigma\in \S_{\I}$, it suffices to construct a representative $\sigma(1)\sigma(2)\sigma(3)$-basis $\beta$ via the transition matrix $T_\alpha^\beta$ from $\alpha$ to $\beta$. Note that $\A_n$ is closed under taking inverses. We summarize the transition matrices $T_\alpha^\beta$ and the resulting matrices $A_\beta(U_{\sigma(0)})$ for all $\sigma\in \S_{\I}$ in Table \ref{tab:transitions} below.

Let $\sigma\in \S_{\I}$ be given.
By Theorem \ref{thm:4&tet}(ii), $\G_A$ admits another $\boxtimes$-module structure satisfying the condition obtained from \textbf{(TET1)} by replacing $U_i$ and $U_j$ with $U_{\sigma(i)}$ and $U_{\sigma(j)}$, respectively.  
Letting $\beta$ be a $\sigma(1)\sigma(2)\sigma(3)$-basis for $\G_A$, this $\boxtimes$-module is isomorphic to $\G_{A_\beta(U_{\sigma(0)})}$.
By Definition \ref{defn:tetAlgebra}, there exists a Lie algebra automorphism $\tilde{\sigma}$ of $\boxtimes$ mapping
\begin{eqnarray*}
x_{ij} &\mapsto & x_{\sigma(i)\sigma(j)}
\qquad 
\text{for all distinct $i,j\in \I$},
\end{eqnarray*}
which was first introduced in \cite[Section 2]{tet05}. 
This new $\boxtimes$-module structure on $\G_A$ is precisely the one obtained from the original $\boxtimes$-module $\G_A$ via pullback along the Lie algebra automorphism $\tilde{\sigma}$.

\begin{table}[htbp]
\centering
\begingroup
\setlength{\arraycolsep}{4pt}
\renewcommand{\arraystretch}{1.08}
\resizebox{\linewidth}{!}{$\displaystyle
\begin{array}{c|c|c}
\sigma
&T_\alpha^\beta &A_\beta(U_{\sigma(0)})
\\
\hline
\hline
0123 
&\begin{pmatrix}I&O\\O&I\end{pmatrix}
&A
\\[10pt]
1032
&\begin{pmatrix}I&-I\\A&-I\end{pmatrix}&A
\\[10pt]
2301
&\begin{pmatrix}O&I\\A&O\end{pmatrix}&A
\\[10pt]
3210
&\begin{pmatrix}A&-I\\A&-A\end{pmatrix}&A
\\
\hline
0321 
&\begin{pmatrix}O&I\\I&O\end{pmatrix}&A^{-1}
\\[10pt]
1230
&\begin{pmatrix}-I&I\\-I&A\end{pmatrix}&A^{-1}
\\[10pt]
2103
&\begin{pmatrix}I&O\\O&A\end{pmatrix}&A^{-1}
\\[10pt]
3012
&\begin{pmatrix}-I&A\\-A&A\end{pmatrix}&A^{-1}
\\[10pt]
\end{array}
\qquad
\begin{array}{c|c|c}
\sigma
&T_\alpha^\beta &A_\beta(U_{\sigma(0)})
\\
\hline
\hline
0213
&\begin{pmatrix}I&O\\I&-I\end{pmatrix}&I-A
\\[10pt]
1302
&\begin{pmatrix}O&I\\A-I&I\end{pmatrix}&I-A
\\[10pt]
2031
&\begin{pmatrix}I&-I\\A&O\end{pmatrix}&I-A
\\[10pt]
3120
&\begin{pmatrix}A-I&I\\O&A\end{pmatrix}&I-A
\\
\hline
0312
&\begin{pmatrix}O&I\\-I&I\end{pmatrix}&(I-A)^{-1}
\\[10pt]
1203
&\begin{pmatrix}I&O\\I&A-I\end{pmatrix}&(I-A)^{-1}
\\[10pt]
2130
&\begin{pmatrix}-I&I\\O&A\end{pmatrix}&(I-A)^{-1}
\\[10pt]
3021
&\begin{pmatrix}I&A-I\\A&O\end{pmatrix}&(I-A)^{-1}
\\[10pt]
\end{array}
\qquad
\begin{array}{c|c|c}
\sigma
&T_\alpha^\beta &A_\beta(U_{\sigma(0)})
\\
\hline
\hline
0231 
&\begin{pmatrix}I&-I\\I&O\end{pmatrix}&I-A^{-1}
\\[10pt]
1320 
&\begin{pmatrix}O&I\\I-A&A\end{pmatrix}&I-A^{-1}
\\[10pt]
2013 
&\begin{pmatrix}I&O\\A&-A\end{pmatrix}&I-A^{-1}
\\[10pt]
3102 
&\begin{pmatrix}I-A&A\\O&A\end{pmatrix}&I-A^{-1}
\\
\hline
0132 
&\begin{pmatrix}-I&I\\O&I\end{pmatrix}&(I-A^{-1})^{-1}
\\[10pt]
1023
&\begin{pmatrix}I&O\\A&I-A\end{pmatrix}&(I-A^{-1})^{-1}
\\[10pt]
2310
&\begin{pmatrix}O&I\\-A&A\end{pmatrix}&(I-A^{-1})^{-1}
\\[10pt]
3201
&\begin{pmatrix}A&I-A\\A&O\end{pmatrix}&(I-A^{-1})^{-1}
\\[10pt]
\end{array}
$}
\endgroup

\caption{The $\sigma(1)\sigma(2)\sigma(3)$-bases $\beta$ and matrices $A_\beta(U_{\sigma(0)})$ for all $\sigma \in \S_{\I}$.}
\label{tab:transitions}
\end{table}

\subsection*{Funding statement}
The research was supported by the National Science and Technology Council of Taiwan under the projects NSTC 115-2115-M-008-006-MY2 and NSTC 115-2115-M-031-002.

\subsection*{Data availability statement}
No datasets were generated or analyzed during the current study.

\subsection*{Acknowledgements}
The first author thanks Prof. Paul Terwilliger for calling his attention to \cite[Problems 10.5 and 10.6]{tet08}.

\subsection*{Conflict-of-interest statement}
The authors have no conflict of interest to declare.

\bibliographystyle{amsplain}
\bibliography{MP}

\end{document}